\documentclass[review,hidelinks,onefignum,onetabnum]{siamart251216}

\usepackage{lipsum}
\usepackage{amsfonts}
\usepackage{graphicx,subfigure}
\usepackage{epstopdf}
\usepackage{algorithmic}
\usepackage{xr-hyper}
\usepackage{cleveref}
\usepackage{nicefrac}
\usepackage{bm}
\usepackage{bbm}
\usepackage{amssymb}
\usepackage{amsmath}
\usepackage{mathabx}
\usepackage{mathrsfs}
\usepackage{mathtools}
\usepackage{empheq}
\usepackage{color}
\usepackage[normalem]{ulem}
\usepackage{stmaryrd}
\usepackage{multirow}
\usepackage[colorinlistoftodos,prependcaption,textsize=tiny]{todonotes}
\usepackage{extarrows}
\usepackage[]{hyperref}

\ifpdf
  \DeclareGraphicsExtensions{.eps,.pdf,.png,.jpg}
\else
  \DeclareGraphicsExtensions{.eps}
\fi

\def\softd{{\leavevmode\setbox1=\hbox{d}%
          \hbox to 1.05\wd1{d\kern-0.4ex{\char039}\hss}}}

\newcommand{\dd}{\mathrm{d}}
\DeclareRobustCommand{\vect}[1]{\boldsymbol{#1}}  % robust: may be used in section titles
\newcommand{\half}{\tfrac{1}{2}}
\newcommand{\abs}[1]{\lvert #1\rvert}

\newcommand{\spc}{s}                                % generic species index
\newcommand{\ion}{\mathrm{I}}                       % ions
\newcommand{\ele}{\mathrm{E}}                       % electrons
\newcommand{\mx}{\mathrm{M}}                        % electromagnetic (Maxwell) block

\newcommand{\rhos}{\rho_{\spc}}                     % density
\newcommand{\us}{\vect{u}_{\spc}}                   % velocity
\newcommand{\ms}{\vect{m}_{\spc}}                   % momentum density
\newcommand{\ps}{p_{\spc}}                          % pressure
\newcommand{\Etot}{\mathcal{E}}                     % total fluid energy density (\Etot_\spc)
\newcommand{\Es}{\Etot_{\spc}}
\newcommand{\gams}{\gamma_{\spc}}                   % ratio of specific heats
\newcommand{\rs}{r_{\spc}}                          % charge-to-mass ratio
\newcommand{\as}{a_{\spc}}                          % sound speed
\newcommand{\Bv}{\vect{B}}                          % magnetic field
\newcommand{\Ev}{\vect{E}}                          % electric field
\newcommand{\jv}{\vect{j}}                          % current density
\newcommand{\rhoc}{\rho_{c}}                        % charge density
\newcommand{\cl}{c}                                 % speed of light
\newcommand{\epsz}{\varepsilon_{0}}                 % permittivity
\newcommand{\muz}{\mu_{0}}                          % permeability
\newcommand{\rg}{\hat r_{g}}                        % normalised Larmor radius
\newcommand{\lD}{\hat\lambda_{D}}                   % normalised Debye length
\newcommand{\massratio}{m_{\ion}/m_{\ele}}

\newcommand{\U}{\vect{U}}                           % conserved variables
\newcommand{\Us}{\U_{\spc}}

\newcommand{\W}{\vect{W}}                           % point-value (non-conservative) variables
\newcommand{\Ws}{\W_{\spc}}
\newcommand{\F}{\vect{F}}                           % flux tensor (f^x, f^y)
\newcommand{\f}{\vect{f}}                           % directional flux
\newcommand{\Src}{\vect{S}}                         % source
\newcommand{\vmap}{\Psi}                            % W = \vmap(U)
\newcommand{\dx}{\Delta x}
\newcommand{\dy}{\Delta y}
\newcommand{\dt}{\Delta t}
\newcommand{\Uav}{\overline{\U}}                    % cell average (\Uav_\K)

\newcommand{\Ulim}{\widehat{\U}}                    % limited value used in the residual
\newcommand{\CFL}{\mathrm{CFL}}                    % CFL number, written out
\newcommand{\CFLref}{\mathrm{CFL}_{\mathrm{ref}}}   % reference CFL number of the OE
\newcommand{\Ncell}{N}                              % cells per direction
\newcommand{\intener}{\mathbf{e}}                   % internal energy
\newcommand{\GtF}{\mathcal{G}_{2F}}                  % admissible set of the two-fluid system

\newcommand{\iph}{{i+\frac{1}{2}}}
\newcommand{\imh}{{i-\frac{1}{2}}}
\newcommand{\jph}{{j+\frac{1}{2}}}
\newcommand{\jmh}{{j-\frac{1}{2}}}

\newcommand{\JA}[1]{{\color{magenta}#1}}

\newcommand*\xbar[1]{%
  \hbox{%
    \vbox{%
      \hrule height 0.5pt % The actual bar
      \kern0.4ex%         % Distance between bar and symbol
      \hbox{%
        \kern-0.05em%      % Shortening on the left side
        \ensuremath{#1}%
        \kern-0.00em%      % Shortening on the right side
      }%
    }%
  }%
}

\newsiamremark{rmk}{Remark}
\newsiamthm{thm}{Theorem}
\newsiamremark{hypothesis}{Hypothesis}
\crefname{hypothesis}{Hypothesis}{Hypotheses}
\newsiamthm{claim}{Claim}
\newsiamthm{prop}{Proposition}

\headers{}{R. Abgrall et al.}

\graphicspath{{figures/}{./}}

\title{A Positivity-Preserving, Divergence-Free PAMPA Scheme for the Multifluid Plasma
\thanks{Submitted to the editors DATE.
\funding{ J. A. and P.\"O. were supported by the German Research Foundation (DFG) under the grant 520756621 (OE
661/4-1). Aditionally, P.\"O. was also supported within DFG-SPP 2410, project 525866748. R.A. has been funded by the Alexander von Humbold Foundation via a  Carl Friedrich von Siemens Research Award.}}}

\author{R\'emi Abgrall\thanks{Institute of Mathematics, University of Z\"{u}rich, 8057 Z\"{u}rich, Switzerland
  (\email{remi.abgrall@math.uzh.ch}).} \and Jaya Agnihotri\thanks{Institute of Mathematics, Clausthal University of Technology, Erzstraße 1, 38678 Clausthal-Zellerfeld, Germany } \and Yongle Liu\thanks{Laboratory of Applied Mathematics, DICAM, University of Trento, via Mesiano 77, 38123 Trento, Italy; Institute of Mathematics, University of Z\"{u}rich, 8057 Z\"{u}rich, Switzerland, \email{liuyl2017@mail.sustech.edu.cn; yongle.liu@math.uzh.ch}).} \and Philipp \"{O}ffner\thanks{Institute of Mathematics, Clausthal University of Technology, Erzstraße 1, 38678 Clausthal-Zellerfeld, Germany (\email{mail@philippoeffner.de}).}}

\usepackage{amsopn}
\usepackage{booktabs}

\begin{document}

\maketitle

%\nolinenumbers

% REQUIRED
\begin{abstract}
The two-fluid model is a possible alternative to the classical ideal magnetohydrodynamics (MHD) equations, as it extends them by considering ions and electrons separately, allowing it to capture several physical effects. It is therefore essential for studying plasma phenomena beyond the scope of ideal MHD, while retaining a fluid-based description that is computationally more tractable than a fully kinetic model. Reliable numerical simulations of such complex plasma phenomena require efficient high-order numerical methods that preserve the underlying physical and mathematical structures of the governing equations. In this paper, we construct a semi-discrete third-order accurate, bound-preserving PAMPA scheme for the two-fluid model on Cartesian meshes. The scheme combines positivity-preserving limiting strategies with local projections to enforce discrete divergence-free and Gauss law constraints on the electromagnetic fields. Furthermore, an oscillation elimination technique is employed to control spurious oscillations while preserving high-order accuracy in smooth regions. In challenging numerical simulations, we verify the accuracy and the structure-preserving properties of our method proposed.
\end{abstract}

% REQUIRED

% REQUIRED

\section{Introduction}\label{intro}

Plasma flows are often modelled by magnetohydrodynamics (MHD), which describes the
plasma as one fluid that conducts electricity~\cite{goedbloed_poedts_2004,Hakim2006}.
MHD is used in plasma astrophysics and fusion
research~\cite{goedbloed_poedts_2004,goedbloed2019magnetohydrodynamics}, e.g.\ for
large-scale instabilities in magnetic fusion devices~\cite{loverich2011} and the
onset of solar eruptions~\cite{jiang2021fundamental}. Ideal MHD assumes quasi-neutrality and neglects the Hall effect, the electron inertia and the displacement current~\cite{Hakim2006,kumar2012entropy}, it is thus valid only on scales much larger than the Larmor radius and the skin depth, and it cannot describe charge separation or collisionless reconnection~\cite{Hakim2006,loverich2011}. The
two-fluid model keeps these effects. It treats ions and electrons as separate compressible Euler fluids, coupled through the Lorentz force and the current to the
complete Maxwell system~\cite{Hakim2006,kumar2012entropy,Agnihotri2024}, and thus captures the Hall effect, charge separation and the resulting dispersive waves~\cite{Hakim2006,Agnihotri2024}. It has been applied to Geospace Environmental Modeling (GEM) Magnetic reconnection~\cite{Birn2001,Hakim2006,loverich2011,wang2020}, the Richtmyer-Meshkov instability~\cite{bond_wheatley_samtaney_pullin_2017} and the interaction of the solar wind with the magnetosphere of the Earth~\cite{wang2020}, and extended to
ten-moment~\cite{wang2020} and relativistic
plasmas~\cite{Balsara2016,Amano2016,bhoriya_high-order_2023,bhoriya_entropy_2023,Agnihotri2025}.

The physics that makes the two-fluid model more general than MHD also makes it harder to solve. Electron inertia, charge separation and the displacement current bring in the plasma and cyclotron frequencies, the Debye length and electromagnetic waves, which must all be resolved if the sources are integrated explicitly~\cite{wang2020}. The sources grow stiff for large charge-to-mass ratios and small Larmor radius~\cite{kumar2012entropy}, implicit or exact source updates remove these limits, but the speed of light still bounds the time step~\cite{kumar2012entropy,wang2020}.
Moreover, numerical fields that violate div-free condition or Gauss's law may
give spurious solutions~\cite{Hakim2006, Agnihotri2024}, and the density and pressure of both species must stay positive~\cite{wang2020}. A robust high-order scheme must
address all of these issues together.

Numerical schemes for the two-fluid model include an approximate Riemann solver
with implicit sources~\cite{Shumlak2003}, wave propagation~\cite{Hakim2006},
DG~\cite{loverich2011}, entropy stable~\cite{kumar2012entropy},
positivity-preserving~\cite{Abgrall2014}, locally implicit~\cite{wang2020} and
hybridizable DG~\cite{ho2024hdg} methods. Most of them meet the divergence
constraints only approximately, through the perfectly hyperbolic form of the
Maxwell equations~\cite{munz2000,Hakim2006,kumar2012entropy}, while multidimensional
Riemann solvers at mesh vertices preserve both constraints
discretely~\cite{Balsara2016,Agnihotri2025,Agnihotri2024}. A more recent family of high-order methods is the Active Flux (AF) method~\cite{eymann2011active,eymann2013multidimensional} evolves, besides the cell
averages, point values on the cell boundaries, which gives a globally continuous
reconstruction and quadratic polynomials give third-order~\cite{abgrall2025triangular}
on a compact stencil~\cite{duan2025afmhd}. The averages are updated conservatively
with fluxes from the point values~\cite{PAMPA_dg_unstructured}, whereas the point
values were originally advanced by exact or approximate evolution operators~\cite{barsukow2021nonlinear}, which are hard to build for multidimensional nonlinear systems without loss of accuracy~\cite{PAMPA_dg_unstructured}. Some approaches instead
discretised the point-value equations in space and integrated them with a
Runge-Kutta method, since the point values need not be conserved, a
non-conservative form, e.g.\ in primitive variables, may be used~\cite{abgrall2023combination,abgrall2025triangular}. This semi-discrete form, called
PAMPA (Point-Average-Moment PolynomiAl-interpreted)~\cite{Abgrall2024a,PAMPA_dg_unstructured},
has been extended to arbitrary order~\cite{abgrall2023extensions,barsukow2025generalized},
to the two-dimensional Euler equations~\cite{abgrall2025semidiscrete}, to triangular~\cite{abgrall2025triangular} and polygonal~\cite{Abgrall2024a} meshes, and to ideal MHD~\cite{duan2025afmhd,liu2025pampa}. To the best of our knowledge, no AF or
PAMPA scheme exists yet for the two-fluid model.
Near discontinuities, high-order schemes produce spurious oscillations, which add
artificial structures and make the computation less robust~\cite{lu2021oscillation}.
Common remedies are limiters, usually applied only in cells flagged by a
troubled-cell indicator~\cite{fu2017new}, artificial
viscosity~\cite{persson2006sub,guermond2011entropy} and blending with a low-order
subcell scheme~\cite{hennemann2021provably,rueda2021entropy,PAMPA_dg_unstructured}. Limiters, however,
can be problem dependent and may spoil properties of the underlying
scheme~\cite{peng2025oedg}. Damping avoids this: the oscillation-free DG method adds
damping terms~\cite{lu2021oscillation}, and the oscillation-eliminating DG method
(OEDG) solves a scale- and evolution-invariant damping equation exactly after each
Runge--Kutta stage, keeping conservation and optimal convergence without
problem-specific parameters~\cite{peng2025oedg,liu2025oedgmhd}. Damping has also been
used for ideal MHD~\cite{liu2025oedgmhd,liu2025pampa} and PAMPA~\cite{PAMPA_dg_unstructured},
whereas an AF scheme for MHD blends with a first-order scheme via a shock
sensor~\cite{duan2025afmhd}.

In this paper we construct a third-order PAMPA scheme for the two-fluid model on
Cartesian meshes. Following~\cite{liu2025pampa}, the point values of each species are
stored in variables in which every value is admissible, and a limiter keeps the
cell-centre value admissible. Local projections make the point values used in the
update of the averages satisfy a discrete divergence-free condition
and a discrete Gauss law for electromagnetic fields. Spurious oscillations are removed by an oscillation elimination in the spirit
of \cite{PAMPA_dg_unstructured}, which was inspired by the oscillation-free techniques developed and applied in \cite{oeDGtri,peng2025oedg,lu2021oscillation}, adapted to the system, jumps are measured in norms
given by the entropy of the fluids and the electromagnetic energy. The damping acts only in cells flagged
by the indicator of~\cite{fu2017new}. We show third-order accuracy on a
smooth solution and compare with the second-order scheme of~\cite{Agnihotri2024, Abgrall2014} on
one- and two-dimensional problems, including the GEM reconnection problem. The scheme
is explicit and does not treat the stiffness of the sources.

The paper is organised as follows. \Cref{sec:tf_plasma_eqns} recalls the two-fluid
model and its constraints. \Cref{sec:numerical_schemes} presents the PAMPA scheme, including the
point-value update, the divergence and Gauss projections and the
oscillation elimination; \cref{sec:cell_average_update} - \cref{sec:ssp_algorithm} give the update
of the cell averages and the time integration and boundary
conditions. Numerical results are reported in \cref{sec:results}, and
\cref{sec_conclusion} concludes.

%================================================================
%   TWO-FLUID PLASMA SYSTEM
%================================================================
 
\section{Two-Fluid Plasma System}
\label{sec:tf_plasma_eqns}
 
Following the standard literature, the two-fluid plasma flow
system is written as
\begin{subequations}\label{eq:tf_fluid}
\begin{align}
  \frac{\partial\rhos}{\partial t}
  + \nabla\cdot(\rhos\us)
  &= 0,
  \label{eq:mass}\\
  \frac{\partial(\rhos\us)}{\partial t}
  + \nabla\cdot\!\left(\rhos\us\us^\top
                       + \ps\mathbb{I}_d\right)
  &= \rs\rhos(\Ev + \us\times\Bv),
  \label{eq:momentum}\\
  \frac{\partial\Es}{\partial t}
  + \nabla\cdot\!\bigl((\Es+\ps)\us\bigr)
  &= \rs\rhos(\us\cdot\Ev),
  \label{eq:energy}\\
  \frac{\partial\Bv}{\partial t}
  + \nabla\times\Ev
  &= \bm{0},
  \label{eq:max_B}\\
  \frac{\partial\Ev}{\partial t}
  - c^2\nabla\times\Bv
  &= -\frac{\jv}{\epsz},
  \label{eq:max_E}\\
  \nabla\cdot\Bv
  &= 0,
  \label{eq:div_B}\\
  \nabla\cdot\Ev
  &= \frac{\rhoc}{\epsz},
  \label{eq:gauss_E}
\end{align}
\end{subequations}
Where, the subscript $\spc\in\{\ion,\ele\}$ represents the ion or electron fluid. Within this framework, $\rhos$ represents the density, $\vect{u}_\spc$ denotes the velocity vector, $\ps$ is the pressure, and $\mathcal{E}_\spc$ is the energy of the fluid. The electric and magnetic fields are denoted by $\Ev$ and $\Bv$, respectively. The charge-to-mass ratios are defined as $\rs=\frac{q_\spc}{m_\spc}$, where $q_\spc$ represents the charge and $m_\spc$ represents the mass of the fluid for the species $\spc\in\{\ion,\ele\}$. The Eqn.~\eqref{eq:mass} represents the conservation of mass, Eqn.~\eqref{eq:momentum} represents the conservation of momentum, and Eqn.~\eqref{eq:energy} represents the conservation of energy for the fluid $\spc\in\{\ion,\ele\}$. The source terms in the system~\eqref{eq:tf_fluid} represent the Lorentz force acting on the fluid due to the presence of electromagnetic fields, $\Ev$ and $\Bv$. The fluid Eqns.~\eqref{eq:tf_fluid} are closed by considering the ideal equation of state,
\begin{equation}
	\label{eq:eqn_of_state}
	\mathcal{E}_\spc=\frac{\ps}{\gams-1}+\frac{1}{2}\rhos|\us|^2
\end{equation}
where $\gams$ is the ratio of specific heats.

In Maxwell's system, $c=1/\sqrt{\muz\epsilon_0}$ is the speed of light, $\epsilon_0$ is the permittivity, $\muz$ is the permeability of free space, $\rhoc$ is total charge density and $\jv$ is the total current density given by,
\begin{equation}
	\label{eq:charge_current_density}
	\rhoc = r_\ion\rho_\ion + r_\ele\rho_\ele, \qquad \jv=r_\ion\rho_\ion \vect{u}_I+ r_\ele\rho_\ele\vect{u}_\ele
\end{equation}
The Eq.~\eqref{eq:max_B} is Faraday's law for the magnetic field, and Eq.~\eqref{eq:max_E} represents Ampere's law for the electric field. The magnetic field $\Bv$ has to satisfy the divergence-free condition given in Eq.~\eqref{eq:div_B}, and the electric field $\Ev$ has to satisfy the divergence constraint Eq.~\eqref{eq:gauss_E} given by Gauss's law.
 
\subsection{Continuous Analysis}
\label{sec:con_analysis}
 
The full 16-component conservative state vector is:
\begin{equation}\label{eq:state_vector}
  \U
  = (\U_\ion^\top,\;\U_\ele^\top,\;\U_\mx^\top)^\top
  \in\mathbb{R}^{16},
\end{equation}
where $\Us = (\rhos,\rhos\us,\Es)^\top$ for $\spc\in\{\ion,\ele\}$, and
$\U_\mx = (B^x,B^y,B^z,E^x,E^y,E^z)^\top$
are the electromagnetic variables.
The vector quantities are
$\us=(u^x_\spc,u^y_\spc,u^z_\spc)$,
$\jv=(j^x,j^y,j^z)$,
$\Ev=(E^x,E^y,E^z)$, and
$\Bv=(B^x,B^y,B^z)$.
 
The System~\eqref{eq:tf_fluid} can be written in conservative form:
\begin{equation}\label{eq:tf_cons_form}
  \frac{\partial\U}{\partial t}
  + \frac{\partial\f^x}{\partial x}
  + \frac{\partial\f^y}{\partial y}
  = \Src(\U),
\end{equation}
where the fluxes are divided into three independent blocks:
\begin{equation}\label{eq:flux_split}
  \f^x
  =(\f_\ion^x,\f_\ele^x,\f_\mx^x),
  \qquad
  \f^y
  =(\f_\ion^y,\f_\ele^y,\f_\mx^y).
\end{equation}
The fluid and Maxwell fluxes are:
\begin{equation}\label{eq:fluid_fluxes}
  \f_\spc^x
  =\begin{pmatrix}
    \rhos u^x_\spc\\
    \rhos(u^x_\spc)^2+\ps\\
    \rhos u^x_\spc u^y_\spc\\
    \rhos u^x_\spc u^z_\spc\\
    (\Es+\ps)u^x_\spc
  \end{pmatrix},
  ~
  \f_\spc^y
  =\begin{pmatrix}
    \rhos u^y_\spc\\
    \rhos u^x_\spc u^y_\spc\\
    \rhos(u^y_\spc)^2+\ps\\
    \rhos u^y_\spc u^z_\spc\\
    (\Es+\ps)u^y_\spc
  \end{pmatrix},
  ~
  \f_\mx^x
  =\begin{pmatrix}
    0\\-E^z\\Ev^y\\0\\c^2B^z\\-c^2B^y
  \end{pmatrix},
  ~
  \f_\mx^y
  =\begin{pmatrix}
    E^z\\0\\-E^x\\-c^2B^z\\0\\c^2B^x
  \end{pmatrix}.
\end{equation}
The three blocks are coupled only through the source
term:
\begin{equation}\label{eq:source_split}
  \Src(\U)
  =(
    \Src_\ion(\U_I,\U_\mx),
    \Src_\ele(\U_\ele,\U_\mx),
    \Src_\mx(\U_i,\U_\ele)),
\end{equation}
where the fluid Lorentz source and the Maxwell current
source are:
\begin{equation}\label{eq:source_terms}
  \Src_\spc(\Us,\U_\mx)
  =\begin{pmatrix}
    0\\
    \rs\rhos(E^x+u^y_\spc B^z-u^z_\spc B^y)\\
    \rs\rhos(E^y+u^z_\spc B^x-u^x_\spc B^z)\\
    \rs\rhos(E^z+u^x_\spc B^y-u^y_\spc B^x)\\
    \rs\rhos(u^x_\spc E^x+u^y_\spc E^y+u^z_\spc E^z)
  \end{pmatrix},
  \qquad
  \Src_\mx(\U_i,\U_\ele)
  = -\frac{1}{\epsz}
  \begin{pmatrix}
    0\\0\\0\\j^x\\j^y\\j^z
  \end{pmatrix}.
\end{equation}
 
\begin{definition}[Admissibility]
\label{def:admissible}
The physically admissible set for the two-fluid plasma
system is:
\begin{equation}\label{eq:admissible}
  \GtF
  = \bigl\{
    \U\in\mathbb{R}^{16} :
    \rhos > 0
    \;\text{ and }\;
    \intener_{\spc}(\Us) > 0
    \;\;\text{for both }\spc\in\{\ion,\ele\}
  \bigr\},
\end{equation}
where
$\intener_{\spc}(\Us)
 = \Es - |\ms|^2/(2\rhos)$
is the internal energy of species~$\spc$.
The electromagnetic variables $\U_\mx$ are unconstrained in sign.
\end{definition}
 
The system~\eqref{eq:tf_cons_form} is hyperbolic
for all $\U\in\GtF$.
The eigenvalues in direction $d\in\{x,y\}$ are:
\begin{equation}\label{eq:eigenvalues}
  \boldsymbol{\Lambda}^d
  = \bigl\{
    u^d_\ion \pm a_i,\; u^d_i,\; u^d_i,\; u^d_i,\;
    u^d_\ele \pm a_\ele,\; u^d_\ele,\; u^d_\ele,\; u^d_\ele,\;
    -c,\;-c,\;0,\;0,\;c,\;c
  \bigr\},
\end{equation}
where $\as = \sqrt{\gams \ps/\rhos}$ is the
acoustic speed of species~$\spc$.
Since the three flux blocks $\f_\ion^d$, $\f_\ele^d$ and $\f_\mx^d$
are independent of each other, each block has its own
decoupled eigenstructure.

The non-conservative variable vector
$\W = (\W_\ion^\top,\W_\ele^\top,\W_\mx^\top)^\top$,
where $\Ws = (q_\spc,u^x_\spc,u^y_\spc,u^z_\spc,s_\spc)^\top$, $\spc\in\{\ion,\ele\}$
and $\W_\mx = \U_\mx = (B^x,B^y,B^z,E^x,E^y,E^z)^\top$. Here, we use the specific entropy $s_\spc=\ln p_\spc-\gams\ln\rhos$ and the following density map, introduced in \cite{Wupampa} and subsequently also applied in the context of MHD in \cite{liu2025pampa}.
\begin{equation}
q_\spc=\ln\!\left(\exp(\rhos/\rho_{\rm ref})-1\right),
 \qquad
 \rhos=\rho_{\rm ref}\ln(1+\exp q_\spc)>0,
 \label{eq:softplus}
\end{equation}
and recover the pressure from
\begin{equation}
 p_\spc=\exp(s_\spc)\rhos^{\gams}>0.
 \label{eq:entropy_pressure_map}
\end{equation}
The point values are evolved using non-conservative quasilinear formulation:
\begin{equation}\label{eq:W_quasilinear}
  \frac{\partial\W}{\partial t}
  + J^x(\W)\,\frac{\partial\W}{\partial x}
  + J^y(\W)\,\frac{\partial\W}{\partial y}
  = \Src(\W),
\end{equation}
with Jacobians defined via the chain rule:
\begin{equation}\label{eq:J_def}
  J^x(\W)
  = \frac{\partial\W}{\partial\U}
    \frac{\partial\f^x}{\partial\U}
    \left(\frac{\partial\W}{\partial\U}\right)^{-1},
  \qquad
  J^y(\W)
  = \frac{\partial\W}{\partial\U}
    \frac{\partial\f^y}{\partial\U}
    \left(\frac{\partial\W}{\partial\U}\right)^{-1}.
\end{equation}
Since the inter-species coupling via $\jv$ and the
Lorentz forces enters only through $\Src(\W)$ and
not through the flux, 
%both Jacobians are
%block-diagonal:
%\begin{equation}\label{eq:blockdiag_J}
%  J^x(\W)
%  = \mathrm{diag}\!\left(
%    J^x_\ion(\W_\ion),\; J^x_\ele(\W_\ele),\; J^x_\mx
%  \right),
%  \qquad
%  J^y(\W)
%  = \mathrm{diag}\!\left(
%    J^y_\ion(\W_\ion),\; J^y_\ele(\W_\ele),\; %J^y_\mx
%  \right).
%\end{equation}
%\paragraph{Fluid Jacobians}
%The acoustic speed $\as = \sqrt{\gams \ps/\rhos}$
%was defined in~\eqref{eq:eigenvalues}. The $5\times5$ primitive Jacobians are:
%\begin{equation}\label{eq:Jx_euler}
%  J^x_\spc
%  =\begin{pmatrix}
%    u^x_\spc & \rhos & 0 & 0 & 0\\
%    0 & u^x_\spc & 0 & 0 & \rhos^{-1}\\
 %   0 & 0 & u^x_\spc & 0 & 0\\
 %   0 & 0 & 0 & u^x_\spc & 0\\
  %  0 & \gams \ps & 0 & 0 & u^x_\spc
  %\end{pmatrix},
  %\qquad
  %J^y_\spc
  %=\begin{pmatrix}
  %  u^y_\spc & 0 & \rhos & 0 & 0\\
  %  0 & u^y_\spc & 0 & 0 & 0\\
  %  0 & 0 & u^y_\spc & 0 & \rhos^{-1}\\
  %  0 & 0 & 0 & u^y_\spc & 0\\
  %  0 & 0 & \gams \ps & 0 & u^y_\spc
  %\end{pmatrix}.
%\end{equation}
%\paragraph{Maxwell Jacobians.}
%For 2D spatial dependence ($\partial_z=0$) with
%state $\W_\mx=(B^x,B^y,B^z,E^x,E^y,E^z)^\top$,
%the constant $6\times6$ Maxwell Jacobians are:
%\begin{equation}\label{eq:maxwell_jacs}
%  J^x_\mx
%  =\begin{pmatrix}
 %   0&0&0&0&0&0\\
 %   0&0&0&0&0&-1\\
 %   0&0&0&0&1&0\\
 %   0&0&0&0&0&0\\
 %   0&0&c^2&0&0&0\\
 %%   0&-c^2&0&0&0&0
  %\end{pmatrix},
  %\qquad
  %J^y_\mx
  %=\begin{pmatrix}
  %  0&0&0&0&0&1\\
  %  0&0&0&0&0&0\\
  %  0&0&0&-1&0&0\\
  %  0&0&-c^2&0&0&0\\
  %  0&0&0&0&0&0\\
  %  c^2&0&0&0&0&0
  %\end{pmatrix}.
%\end{equation}
both Jacobians are block-diagonal:
\begin{equation}\label{eq:blockdiag_J}
  J^x(\W)
  = \mathrm{diag}\!\left(
    J^x_\ion(\W_\ion),\; J^x_\ele(\W_\ele),\; J^x_\mx
  \right),
  \qquad
  J^y(\W)
  = \mathrm{diag}\!\left(
    J^y_\ion(\W_\ion),\; J^y_\ele(\W_\ele),\; J^y_\mx
  \right).
\end{equation}

\paragraph{Fluid Jacobians}
The fluid variables are
$\W_\spc=(q_\spc,u^x_\spc,u^y_\spc,u^z_\spc,s_\spc)^\top$,
where the density and pressure are recovered from \eqref{eq:softplus} and \eqref{eq:entropy_pressure_map}. 
To shorten notation, we introduce
$
  \rho_{q,\spc}
  :=\frac{\partial\rhos}{\partial q_\spc}
  =\rho_{\rm ref}
    \frac{\exp(q_\spc)}{1+\exp(q_\spc)}.
$
The acoustic speed
$\as=\sqrt{\gams\ps/\rhos}$
was defined in~\eqref{eq:eigenvalues}. The $5\times5$ fluid Jacobians
in the transformed variables are given by
\begin{equation}\label{eq:Jx_euler}
  J^x_\spc
  =\begin{pmatrix}
    u^x_\spc & \dfrac{\rhos}{\rho_{q,\spc}} & 0 & 0 & 0\\[2mm]
    \dfrac{\gams\ps\rho_{q,\spc}}{\rhos^2}
      & u^x_\spc & 0 & 0 & \dfrac{\ps}{\rhos}\\[2mm]
    0 & 0 & u^x_\spc & 0 & 0\\
    0 & 0 & 0 & u^x_\spc & 0\\
    0 & 0 & 0 & 0 & u^x_\spc
  \end{pmatrix},
  \qquad
  J^y_\spc
  =\begin{pmatrix}
    u^y_\spc & 0 & \dfrac{\rhos}{\rho_{q,\spc}} & 0 & 0\\[2mm]
    0 & u^y_\spc & 0 & 0 & 0\\
    \dfrac{\gams\ps\rho_{q,\spc}}{\rhos^2}
      & 0 & u^y_\spc & 0 & \dfrac{\ps}{\rhos}\\[2mm]
    0 & 0 & 0 & u^y_\spc & 0\\
    0 & 0 & 0 & 0 & u^y_\spc
  \end{pmatrix}.
\end{equation}

\paragraph{Maxwell Jacobians.}
For 2D spatial dependence ($\partial_z=0$) with
state $\W_\mx=(B^x,B^y,B^z,E^x,E^y,E^z)^\top$,
the constant $6\times6$ Maxwell Jacobians are:
\begin{equation}\label{eq:maxwell_jacs}
  J^x_\mx
  =\begin{pmatrix}
    0&0&0&0&0&0\\
    0&0&0&0&0&-1\\
    0&0&0&0&1&0\\
    0&0&0&0&0&0\\
    0&0&c^2&0&0&0\\
    0&-c^2&0&0&0&0
  \end{pmatrix},
  \qquad
  J^y_\mx
  =\begin{pmatrix}
    0&0&0&0&0&1\\
    0&0&0&0&0&0\\
    0&0&0&-1&0&0\\
    0&0&-c^2&0&0&0\\
    0&0&0&0&0&0\\
    c^2&0&0&0&0&0
  \end{pmatrix}.
\end{equation}

\begin{rmk}
    The conservative variables of species $\spc$ are then
\begin{equation}
 \U_\spc=
 \left(\rhos,\rhos\vect{u}_\spc,
 \frac{p_\spc}{\gams-1}
 +\frac{\rhos}{2}|\vect{u}_\spc|^2\right)^\top.
 \label{eq:species_inverse_map}
\end{equation}
Consequently,
\begin{equation}
 \vmap^{-1}(\W)\in\GtF
 \qquad\text{for every finite }\W\in\mathbb{R}^{16}.
 \label{eq:automatic_point_admissibility}
\end{equation}
Thus, the point-value update is algebraically positivity preserving after
mapping back to conservative variables.  This statement concerns the
species densities and internal energies only; it is not a proof that a
cell-average update including the physical two-fluid source remains in
$\GtF$.
\end{rmk}

\section{Numerical schemes}
\label{sec:numerical_schemes}

We discretize the conservative system~\eqref{eq:tf_cons_form} for the
cell averages and the nonconservative system~\eqref{eq:W_quasilinear} for
the interface point values.  The construction follows the numerical fluxes based 
PAMPA philosophy of~\cite{liu2025pampa}.

\subsection{Mesh, degrees of freedom, and notation}
\label{sec:mesh_dofs}

\begin{figure}[htbp]
    \centering
    \begin{tikzpicture}[scale=0.7]
        % Square
        \draw[thick] (0,0) rectangle (6,6);

        % Corner points (blue)
        \fill[blue] (0,6) circle (2.5pt);
        \fill[blue] (6,6) circle (2.5pt);
        \fill[blue] (0,0) circle (2.5pt);
        \fill[blue] (6,0) circle (2.5pt);

        % Midpoint values (red)
        \fill[red] (3,6.1) rectangle +(0.16,-0.16);
        \fill[red] (3,-0.1) rectangle +(0.16,0.16);
        \fill[red] (-0.1,3) rectangle +(0.16,-0.16);
        \fill[red] (6.1,3) rectangle +(-0.16,-0.16);

        % Labels: top
        \node[above=4pt] at (3,6) {$\W_{i,\jph}$};

        % Labels: corners
        \node[above left=3pt] at (0,6) {$\W_{\imh,\jph}$};
        \node[above right=3pt] at (6,6) {$\W_{\iph,\jph}$};

        % Labels: left and right
        \node[left=5pt] at (0,3) {$\W_{\imh,j}$};
        \node[right=5pt] at (6,3) {$\W_{\iph,j}$};

        % Labels: bottom
        \node[below left=3pt] at (0,0) {$\W_{\imh,\jmh}$};
        \node[below right=3pt] at (6,0) {$\W_{\iph,\jmh}$};
        \node[below=4pt] at (3,0) {$\W_{i,\jmh}$};

    \end{tikzpicture}
    \caption{Interface point values shared by neighbouring celles}
    \label{fig:stencil}
\end{figure}
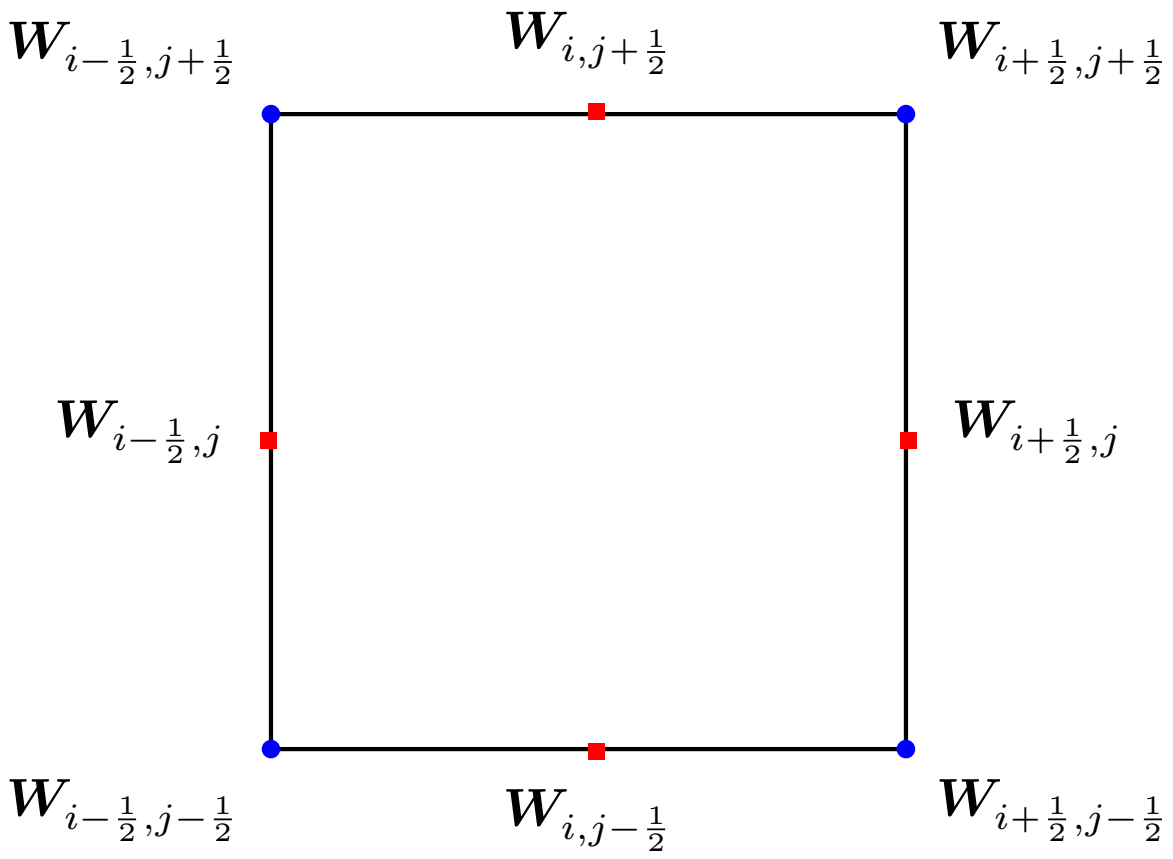

Let $\Omega\subset\mathbb{R}^{2}$ be covered by a uniform Cartesian mesh
of $N_x\times N_y$ cells
\[
 I_{ij}=[x_{i-\half},x_{i+\half}]
        \times[y_{j-\half},y_{j+\half}],
 \qquad |I_{ij}|=\dx\dy,
\]
with center $(x_i,y_j)$.  Each cell carries one conservative cell
average
\begin{equation}
 \Uav_{ij}(t)
 \approx\frac{1}{\dx\dy}\iint_{I_{ij}}\U(x,y,t)\,\mathrm{d}x\,\mathrm{d}y
 \label{eq:cell_average_dof}
\end{equation}
and eight interface point values in the nonconservative variables:
four edge-midpoint values
$\W_{i\pm\frac12,j},\W_{i,j\pm\frac12}$ and four corner
values
$\W_{i\pm\frac12,j\pm\frac12}$.
Their locations are shown in Fig.~\ref{fig:stencil}.  We write
\begin{equation*}
    \U_{i\pm\frac12,j}=\vmap^{-1}(\W_{i\pm\frac12,j}),\quad  \U_{i,j\pm\frac12}=\vmap^{-1}(\W_{i,j\pm\frac12}),\quad  \U_{i\pm\frac12,j\pm\frac12}=\vmap^{-1}(\W_{i\pm\frac12,j\pm\frac12})
\end{equation*}

The cell average is evolved with the conservative formulation \eqref{eq:tf_fluid}, whereas
the interface values are evolved with the quasilinear equation for the purpose of automatically positivity preservation.  The
two representations are coupled only through explicit variables transformations
and the Simpson identities stated below. 

\subsection{Biparabolic interpretation and Simpson identities}
\label{sec:biparabolic_simpson}

For each cell, let $\mathbf{P}_{ij}:I_{ij}\to\mathbb{R}^{16}$ denote the
biparabolic polynomial interpreted from the conservative cell average
and the eight conservative interface values:
\begin{equation}
 \frac{1}{\dx\dy}\iint_{I_{ij}}\mathbf{P}_{ij}(x,y)
 \,\mathrm{d}x\,\mathrm{d}y=\Uav_{ij},
 ~
 \mathbf{P}_{ij}(x^{P},y^{Q})=\U_{PQ},~ P\in\{i,i\pm\frac12\},~ Q\in\{j,j\pm\frac12\}.
 \label{eq:reconstruction_match}
\end{equation}
No polynomial coefficients are needed in the implementation.  Exact
tensor-product Simpson quadrature gives
\begin{equation}
\begin{aligned}
 \Uav_{ij}
 ={}&\frac{16}{36}\U^c_{ij}
 +\frac{1}{36}\left(
 \U_{\imh,\jmh}+\U_{\imh,\jph}+\U_{\iph,\jmh}+\U_{\iph,\jph}\right)\\
 &+\frac{4}{36}\left(
 \U_{i,\jmh}+\U_{i,\jph}+\U_{\imh,j}+\U_{\iph,j}\right),
\end{aligned}
 \label{eq:Simpson}
\end{equation}
where $\U^c_{ij}=\mathbf{P}_{ij}(x_i,y_j)$. Hence
\begin{equation}
\begin{aligned}
 \U^c_{ij}
 ={}&\frac{36}{16}\Uav_{ij}
 -\frac{1}{16}\left(
 \U_{\imh,\jmh}+\U_{\imh,\jph}+\U_{\iph,\jmh}+\U_{\iph,\jph}\right)\\
 &-\frac{4}{16}\left(
 \U_{i,\jmh}+\U_{i,\jph}+\U_{\imh,j}+\U_{\iph,j}\right).
\end{aligned}
 \label{eq:cell_centre}
\end{equation}
Although the interface states lie in $\GtF$ by
\eqref{eq:automatic_point_admissibility}, the extrapolatory signs in
\eqref{eq:cell_centre} imply that $\U^c_{ij}$ need not be admissible.
The center-state limiter in Sec.~\ref{sec:center_pp_limiter} addresses
this issue.

\subsection{Nonconservative evolution of interface point values}
\label{sec:pointvalue}

At an interface point, the quasilinear system is written as
\begin{equation}
 \partial_t\W+\mathbf{J}^x(\W)\partial_x\W
 +\mathbf{J}^y(\W)\partial_y\W=\Src(\W).
 \label{eq:point_quasilinear_repeated}
\end{equation}
We use the signed Lax-Friedrichs splitting
\begin{equation}
 (\mathbf{J}^\ell)^\pm
 =\frac{1}{2}\left(\mathbf{J}^\ell
 \pm\lambda^\ell_{\rm LF}\mathbf{I}\right),
 \qquad \ell\in\{x,y\},
 \label{eq:lf_matrices}
\end{equation}
where $\lambda^\ell_{\rm LF}$ bounds the spectral radius of
$\mathbf{J}^\ell$ over the adjacent states.

% and for example the one used in the evolution of is given by
%\[
%\lambda_{i+\frac{1}{2},j}^{\mathrm{LF}}=\max \left(\max_{\alpha \in \{\ion,\ele\}}\left(|u_{\alpha,i,j}^{x}| + a_{\alpha,i,j},\;|u_{\alpha,i+1,j}^{x}| + a_{\alpha,i+1,j}\right),\; c\right)\]
With this convention,
$(\mathbf{J}^\ell)^-$ is negative semidefinite in the scalar linear
case, and the upwind product contains a plus sign:
\begin{equation}
 (\mathbf{J}^\ell D^\ell)^{\rm upw}
 :=(\mathbf{J}^\ell)^+D^{\ell,L}
  +(\mathbf{J}^\ell)^-D^{\ell,R}.
 \label{eq:lf_split}
\end{equation}
Here $D^{\ell,L}$ and $D^{\ell,R}$ denote derivatives supplied by the
cells on the negative and positive sides of the interface,
respectively. 

For example, the right-edge midpoint satisfies
\begin{equation}
 \frac{\mathrm{d}}{\mathrm{d}t}\W_{\iph,j}
 =-(\mathbf{J}^xD^x)^{\rm upw}_{i+\half,j}
  -\mathbf{J}^y_{i+\half,j}D^y_{i+\half,j}
  +\Src\!\left(\W_{\iph,j}\right),
 \label{eq:pv_update_edge}
\end{equation}
with
\begin{equation}
\begin{aligned}
 D^{x,L}_{i+\half,j}
 ={}&\frac{1}{4\dx}\Bigl[
 4\{-9\overline{\W}_{ij}
 +2(\W_{\imh,j}+2\W_{\iph,j})\}
 +4(\W_{i,\jmh}+\W_{i,\jph})\\
 &\hspace{2mm}
 +\W_{\imh,\jmh}+\W_{\iph,\jmh}+\W_{\imh,\jph}+\W_{\iph,\jph}
 \Bigr],\\
 D^{x,R}_{i+\half,j}
 ={}&-\frac{1}{4\dx}\Bigl[
 -36\overline{\W}_{i+1,j}
 +8(2\W_{\iph,j}+\W_{i+\frac{3}{2},j})+4(\W_{i+1,\jmh}+\W_{i+1,\jph})\\
 &\hspace{2mm}
 +\W_{\iph,\jmh}+\W_{i+\frac{3}{2},\jmh}
 +\W_{\iph,\jph}+\W_{i+\frac{3}{2},\jph}
 \Bigr],\\
 D^y_{i+\half,j}
 ={}&\frac{\W_{\iph,\jph}-\W_{\iph,\jmh}}{\dy}.
\end{aligned}
 \label{eq:Dx_stencils}
\end{equation}
The quantity $\overline{\W}_{ij}$ is the Simpson-weighted value formed
from the limited center and interface states in $\W$-variables; it is
not the nonlinear transformation $\vmap(\Uav_{ij})$.

At the top-edge midpoint,
\begin{equation}
 \frac{\mathrm{d}}{\mathrm{d}t}\W_{i,\jph}
 =-\mathbf{J}^x_{i,j+\half}D^x_{i,j+\half}
  -(\mathbf{J}^yD^y)^{\rm upw}_{i,j+\half}
  +\Src\!\left(\W_{i,\jph}\right),
 \label{eq:pv_update_top}
\end{equation}
where $D^x_{i,j+\half}=(\W_{\iph,\jph}-\W_{\imh,\jph})/\dx$ and the
one-sided $y$-derivatives are obtained from
\eqref{eq:Dx_stencils} by exchanging $x$ and $y$.
At the top-right vertex,
\begin{equation}
 \frac{\mathrm{d}}{\mathrm{d}t}\W_{\iph,\jph}
 =-(\mathbf{J}^xD^x)^{\rm upw}_{i+\half,j+\half}
  -(\mathbf{J}^yD^y)^{\rm upw}_{i+\half,j+\half}
  +\Src\!\left(\W_{\iph,\jph}\right),
 \label{eq:pv_update_corner}
\end{equation}
with the standard one-sided quadratic derivatives
\begin{equation}
\begin{aligned}
 D^{x,L}_{i+\half,j+\half}
 &=\frac{\W_{i-\half,j+\half}-4\W_{i,j+\half}
 +3\W_{i+\half,j+\half}}{\dx},\\
 D^{x,R}_{i+\half,j+\half}
 &=\frac{4\W_{i+1,j+\half}-3\W_{i+\half,j+\half}
 -\W_{i+\frac32,j+\half}}{\dx},\\
 D^{y,L}_{i+\half,j+\half}
 &=\frac{\W_{i+\half,j-\half}-4\W_{i+\half,j}
 +3\W_{i+\half,j+\half}}{\dy},\\
 D^{y,R}_{i+\half,j+\half}
 &=\frac{4\W_{i+\half,j+1}-3\W_{i+\half,j+\half}
 -\W_{i+\half,j+\frac32}}{\dy}.
\end{aligned}
 \label{eq:corner_stencils}
\end{equation}
The other five point updates follow by symmetry.  The source
$\Src=(\partial\vmap/\partial\U)\mathbf{s}(\U)$ is evaluated at the
point state and included at every Runge--Kutta stage. 
The transformed source term is given by elementary calculations 
$
  \Src(\W)
  =( 
    \Src_{W,\ion}, 
    \Src_{W,\ele}, 
    \Src_{W,\mx})^T
$
where, for $\spc\in\{\ion,\ele\}$,
$
  \Src_{W,\spc}
  = (
    0,
    r_\spc(\Ev+\us\times\Bv),
    0
)^T
 $ and $
  \Src_{W,\mx}
  =
  -\frac{1}{\epsz}(
    0,0,0,j^x,j^y,j^z)^T
$. They are evaluated at the corresponding points.

In the subsequent subsections, we describe how to adjust these point values to satisfy the discrete divergence constraints.
\subsection{Local enforcement of the divergence constraints}
\label{sec:local_divergence_projection}

{In this subsection, we} follow {the techniques introduced in} \cite{liu2025pampa}, we define Simpson averages of the face-normal magnetic field by
\begin{equation}
\begin{aligned}
 \bar B^{x}_{i\pm\frac12,j}&=\tfrac16B^{x}_{i\pm\frac12,\jmh}
 +\tfrac46B^{x}_{i\pm\frac12,j}+\tfrac16B^{x}_{i\pm\frac12,\jph},\\
 \bar B^{y}_{i,j\pm\frac{1}{2}}&=\tfrac16B^{y}_{\imh,j\pm\frac12}
 +\tfrac46B^{y}_{i,j\pm\frac12}+\tfrac16B^{y}_{\iph,j\pm\frac12}.
\end{aligned}
 \label{eq:kc2:A:face_avgs}
\end{equation}
Then, computing the magnetic residual
\begin{equation}
 R^B_{ij}
 =\frac{\bar B^{x}_{\iph,j}-\bar B^{x}_{\imh,j}}{\dx}
 +\frac{\bar B^{y}_{i,\jph}-\bar B^{y}_{i,\jmh}}{\dy}.
 \label{eq:kc2:A:residual}
\end{equation}
Applying $-A_x^B$ on the right face, $+A_x^B$ on the left face,
$-A_y^B$ on the top face, and $+A_y^B$ on the bottom face, at all three
quadrature points of each face, gives zero residual when
\begin{equation}
 A_x^B=\frac{\dx R^B_{ij}}
 {2\{1+(\dx/\dy)^2\}},
 \qquad
 A_y^B=\frac{\dy R^B_{ij}}
 {2\{1+(\dy/\dx)^2\}}.
 \label{eq:kc2:A:solution}
\end{equation}
To be specific, this discrete divergence free (DDF) correction is applied to the \emph{face-normal} field
components at \emph{all three points} on each face:
\begin{align*}
  &\tilde{B}^{x,RB}_{ij}
    = B^{x}_{\iph,\jmh} - A^B_x,
  \quad \tilde{B}^{x,RM}_{ij}
    = B^{x}_{\iph,j} - A^B_x,\quad \tilde{B}^{x,RT}_{ij}
    = B^{x}_{\iph,\jph} - A^B_x,\\
  &\tilde{B}^{x,LB}_{ij}
    = B^{x}_{\imh,\jmh} + A^B_x,
  \quad \tilde{B}^{x,LM}_{ij}
    = B^{x}_{\imh,j} + A^B_x,\quad \tilde{B}^{x,LT}_{ij}
    = B^{x}_{\imh,\jph} + A^B_x.
\end{align*}
\begin{align*}
  &\tilde{B}^{y,LB}_{ij}
    = B^{y}_{\imh,\jmh} - A^B_y,
  \quad \tilde{B}^{y,BM}_{ij}
    = B^{y}_{i,\jmh} - A^B_y,\quad
    \tilde{B}^{y,RB}_{ij}
    = B^{y}_{\iph,\jmh} - A^B_y,\\
  &\tilde{B}^{y,LT}_{ij}
    = B^{y}_{\imh,\jph} + A^B_y,
  \quad \tilde{B}^{y,TM}_{ij}
    = B^{y}_{i,\jph} + A^B_y,\quad
    \tilde{B}^{y,RT}_{ij}
    = B^{y}_{\iph,\jph} + A^B_y.
\end{align*}
 While $B^z$, all components of $\Ev$, and all fluid variables
$(q_\spc,\vect{u}_\spc,s_\spc)$ are unchanged here. Therefore, the corrected Simpson-weighted face averages satisfy:
\begin{equation*}
  \tilde{\bar{B}}^{x}_{i\pm\frac12,j}
    = \bar{B}^{x}_{i\pm\frac12,j} \mp A^B_x,
  \quad
  \tilde{\bar{B}}^{y}_{i,j\pm\frac12}
    = \bar{B}^{y}_{i,j\pm\frac12} \mp A^B_y.
\end{equation*}
Hence
\begin{equation}\label{eq:kc2:A:verify}
\begin{aligned}
  (\nabla_h\cdot\tilde{\Bv})_{ij}
  &=
  \frac{(\bar{B}^{x,R}_{ij}-A^B_x)
        -(\bar{B}^{x,L}_{ij}+A^B_x)}{\dx}
  +
  \frac{(\bar{B}^{y,T}_{ij}-A^B_y)
        -(\bar{B}^{y,B}_{ij}+A^B_y)}{\dy}
 \\
 &=
  R^B_{ij}
  -\underbrace{\left(\frac{2A^B_x}{\dx}
               +\frac{2A^B_y}{\dy}\right)}_{=\,R^B_{ij}}
  = 0.
  \end{aligned}
\end{equation}

The electric projection is analogous.  Let the face averages
$\bar E^{x,R/L}_{ij}$ and $\bar E^{y,T/B}_{ij}$ be defined as in
\eqref{eq:kc2:A:face_avgs}, and let $\rho^{G}_{c,ij}$ denote the charge
density used in the discrete Gauss law.  Then
\begin{equation}
 R^E_{ij}
 =\frac{\bar E^{x,R}_{ij}-\bar E^{x,L}_{ij}}{\dx}
 +\frac{\bar E^{y,T}_{ij}-\bar E^{y,B}_{ij}}{\dy}
 -\frac{\rho^{G}_{c,ij}}{\epsz},
 \label{eq:kc2:B:residual1}
\end{equation}
and the same formulas as in~\eqref{eq:kc2:A:solution}, with
$R^B_{ij}$ replaced by $R^E_{ij}$, enforce the cell-local Gauss law.
The target $\rho^{G}_{c,ij}$ must be chosen consistently with the
discrete charge-continuity update; taking it from an unrelated point or
quadrature rule generally destroys propagation of Gauss' law. More precisely, we compute the discrete charge density from the current
cell-average densities:
\begin{equation}\label{eq:kc2:B:charge}
  \rho_{c,ij}
  = r_\ion\,\bar{\rho}_{\ion,ij} + r_\ele\,\bar{\rho}_{\ele,ij},
\end{equation}
where $\rs = q_\spc/m_\spc$ is the charge-to-mass ratio (This must be recomputed at every RK stage, since the fluid densities evolve), and the Simpson-weighted face averages of the normal electric
components $E^x$ and $E^y$
using the similar formulas~\eqref{eq:kc2:A:face_avgs}:
\begin{equation}\label{eq:kc2:B:face_avgs}
\begin{aligned}
 \bar E^{x}_{i\pm\frac12,j}&=\tfrac16E^{x}_{i\pm\frac12,\jmh}
 +\tfrac46E^{x}_{i\pm\frac12,j}+\tfrac16E^{x}_{i\pm\frac12,\jph},\\
 \bar E^{y}_{i,j\pm\frac{1}{2}}&=\tfrac16E^{y}_{\imh,j\pm\frac12}
 +\tfrac46E^{y}_{i,j\pm\frac12}+\tfrac16E^{y}_{\iph,j\pm\frac12}.
\end{aligned}
\end{equation}
The Gauss residual measures the deviation from the
physical Gauss law~\eqref{eq:gauss_E}:
\begin{equation}\label{eq:kc2:B:residual}
  R^{E}_{ij}
  \;:=\;
  (\nabla_h\cdot\Ev)_{ij} - \frac{\rho_{c,ij}}{\epsz},
\end{equation}
where the discrete divergence expands explicitly as
\begin{equation*}
  (\nabla_h\cdot\Ev)_{ij}
  = \frac{\bar{E}^{x,R}_{ij} - \bar{E}^{x,L}_{ij}}{\dx}
  + \frac{\bar{E}^{y,T}_{ij} - \bar{E}^{y,B}_{ij}}{\dy}.
\end{equation*}
Note that $R^E_{ij}$ measures deviation from
$\rho_{c,ij}/\epsz$~\eqref{eq:kc2:A:residual}.

We seek $(A^E_x,A^E_y)\in\mathbb{R}^2$ minimizing
$(A^E_x)^2+(A^E_y)^2$ subject to the constraint
\begin{equation}\label{eq:kc2:B:constraint}
  \frac{2A^E_x}{\dx} + \frac{2A^E_y}{\dy} = R^E_{ij}.
\end{equation}
The identical Lagrangian calculation gives the
unique minimum-norm solution:
\begin{equation}\label{eq:kc2:B:solution}
  A^E_x = \frac{\dx\cdot R^E_{ij}}
               {2\!\left(1+\big(\frac{\dx}{\dy}\big)^2\right)},
  \qquad
  A^E_y = \frac{\dy\cdot R^E_{ij}}
               {2\!\left(1+\big(\frac{\dy}{\dx}\big)^2\right)}.
\end{equation}
 
The correction is applied to the \emph{face-normal} field
components at \emph{all three points} on each face:
\begin{align*}
  &\tilde{E}^{x,RB}_{ij}
    = E^{x}_{\iph,\jmh} - A^E_x,
  \quad \tilde{E}^{x,RM}_{ij}
    = E^{x}_{\iph,j} - A^E_x,\quad \tilde{E}^{x,RT}_{ij}
    = E^{x}_{\iph,\jph} - A^E_x,\\
  &\tilde{E}^{x,LB}_{ij}
    = E^{x}_{\imh,\jmh} + A^E_x,
  \quad \tilde{E}^{x,LM}_{ij}
    = E^{x}_{\imh,j} + A^E_x,\quad \tilde{E}^{x,LT}_{ij}
    = E^{x}_{\imh,\jph} + A^E_x.
\end{align*}
\begin{align*}
  &\tilde{E}^{y,LB}_{ij}
    = E^{y}_{\imh,\jmh} - A^E_y,
  \quad \tilde{B}^{y,BM}_{ij}
    = E^{y}_{i,\jmh} - A^E_y,\quad
    \tilde{E}^{y,RB}_{ij}
    = E^{y}_{\iph,\jmh} - A^E_y,\\
  &\tilde{E}^{y,LT}_{ij}
    = E^{y}_{\imh,\jph} + A^E_y,
  \quad \tilde{B}^{y,TM}_{ij}
    = E^{y}_{i,\jph} + A^E_y,\quad
    \tilde{E}^{y,RT}_{ij}
    = E^{y}_{\iph,\jph} + A^E_y.
\end{align*}
While $E^z$, all components of $\Bv$ (including the
$\tilde{\Bv}$ already corrected by DDF), and all fluid
variables are unchanged here.
 
By the same calculation as~\eqref{eq:kc2:A:verify}:
\begin{equation}\label{eq:kc2:B:verify}
(\nabla_h\cdot\tilde{\Ev})_{ij}
  = \underbrace{(\nabla_h\cdot\Ev)_{ij}}_{=\;R^E_{ij}\;+\;\rho_{c,ij}/\epsz}
  - \underbrace{\left(\frac{2A^E_x}{\dx}
               + \frac{2A^E_y}{\dy}\right)}_{=\;R^E_{ij}}
  = \frac{\rho_{c,ij}}{\epsz}.
\end{equation}

\subsection{Conservative cell-average update and source quadrature}
\label{sec:cell_average_update}
The cell average is updated in the conservative form
\eqref{eq:tf_cons_form} and its semi-discretization. Written as
\begin{equation}\label{eq:uave_semi}
    \partial\Uav_{ij}/\partial t = -\mathcal{R}_{ij},
\end{equation}
with the residual
consisting of a flux part and a source part,
\begin{equation}\label{eq:ave_residual}
  \mathcal{R}_{ij}
  \;=\;
  \frac{1}{|I_{ij}|}\sum_{e\subset\partial I_{ij}}
        |e|\,\widehat{\F}_{e}
  \;-\;
  \overline{\Src}_{ij},
\end{equation}
where $\widehat{\F}_{e}$ is the numerical flux through the edge $e$ in the
direction of $\bm{n}_e$, the outward unit normal of $I_{ij}$ on $e$, and
$\overline{\Src}_{ij}$ is the cell average of the source.

Both the flux and the source are evaluated on the limited values
$\Ulim$ produced by the per-stage steps. These steps act cell by cell, so a point value shared by two
cells carries in general two different limited values, one per cell.
We denote by $\Ulim^{P}_{ij}$ the limited value of cell $I_{ij}$ at its
boundary point $P$, and by $\Ulim^{c}_{ij}$ the cell centre recovered
from~\eqref{eq:cell_centre}.

The flux integral along each edge is evaluated by Simpson's rule on the
three points of the edge
\begin{equation}\label{eq:edge_simpson}
  \widehat{\F}_{e}
  \;=\;
  \tfrac{1}{6}\,\mathcal{F}\bigl(\Ulim^{-}_{e,1},\Ulim^{+}_{e,1};\bm{n}_e\bigr)
  +\tfrac{4}{6}\,\mathcal{F}\bigl(\Ulim^{-}_{e,2},\Ulim^{+}_{e,2};\bm{n}_e\bigr)
  +\tfrac{1}{6}\,\mathcal{F}\bigl(\Ulim^{-}_{e,3},\Ulim^{+}_{e,3};\bm{n}_e\bigr),
\end{equation}
where $\Ulim^{-}_{e,q}$ is the limited value of the cell $I_{ij}$ at the
$q$-th point of $e$, and $\Ulim^{+}_{e,q}$ that of the neighbouring cell
sharing $e$. 

At each quadrature point the two traces are combined by a Lax-Friedrichs flux,
\begin{equation}\label{eq:lf_two_state}
  \mathcal{F}(\U^-,\U^+;\bm{n})
  \;=\;
  \tfrac{1}{2}\left[\F(\U^-)+\F(\U^+)\right]\!\cdot\!\bm{n}
  \;-\;
  \tfrac{1}{2}\,\alpha_{b,d}\,\left(\U^+-\U^-\right),
\end{equation}
applied block by block ($b$ = ion, electron, Maxwell; $d$ = the direction of
$\bm{n}$). 
The wave speed is taken as a global maximum over the mesh, per block and
direction:
\begin{equation}\label{eq:alpha_global} 
  \alpha_{\mathrm{fl},d} = \max_{I_{ij}}\ \max_{s\in\{\ion,\ele\}}
     \bigl(|u_{s,d}| + a_s\bigr)_{ij},
  \qquad
  \alpha_{\mathrm{EM},d} = c,
\end{equation}
with $a_s = \sqrt{\gamma p_s/\rho_s}$. The same value
$\alpha_{\mathrm{fl},d}$ is used for both fluid blocks, so that the
dissipation acts identically on ions and electrons and does not create
charge from a quasi-neutral state.

The source of~\eqref{eq:tf_cons_form}
is integrated over the cell with the tensor-product Simpson rule on the
nine points of the cell,
\begin{equation}\label{eq:source_simpson9}
  \overline{\Src}_{ij}
  \;=\;
  \frac{1}{36}\Bigl[
     16\,\Src\bigl(\Ulim^{c}_{ij}\bigr)
   + 4\!\!\sum_{P\in\{LM,RM,BM,TM\}}\!\!\Src\bigl(\Ulim^{P}_{ij}\bigr)
   + \!\!\sum_{P\in\{LB,RB,LT,RT\}}\!\!\Src\bigl(\Ulim^{P}_{ij}\bigr)
  \Bigr].
\end{equation}
The source is thus evaluated on the same limited values and the same
points as the edge fluxes.

\subsection{Cell-center positivity limiter}
\label{sec:center_pp_limiter}

{Let $\widetilde{\U}^{Q}_{ij}$ denote the cell-local states after the
local divergence projections, with the center $\widetilde{\U}^{c}_{ij}$
recovered from~\eqref{eq:cell_centre}.  The projections change only
$\mathbf E$ and $\mathbf B$, which have no admissibility condition, so
the limiter acts on the fluid variables only, and on each species
separately.  For species $\spc$ we scale the nine fluid states
$\widetilde{\U}^{Q}_{\spc,ij}$ toward the species cell average,
\begin{equation}
 \check{\U}^{Q}_{\spc,ij}
 =\Uav_{\spc,ij}+\theta^{\rm pp}_{\spc,ij}
  \left(\widetilde{\U}^{Q}_{\spc,ij}-\Uav_{\spc,ij}\right),
 \quad Q\in\{c,LM,RM,BM,TM,LB,RB,LT,RT\},
 \label{eq:common_scaling_limiter}
\end{equation}
and leave $\mathbf E$ and $\mathbf B$ unchanged.  Since the factor is
the same at all nine points, the Simpson identity is kept and the cell
average is not changed; the limiter does not act on $\mathbf B$ and
$\mathbf E$, so it does not change the discrete divergence or Gauss law.\\
The factor is obtained in two steps.  First, with the floor
$\epsilon_\rho=\min(10^{-13},\bar\rho_\spc)$,
\begin{equation}
 \theta_{\rho,\spc}
 =\begin{cases}
 1, & \widetilde\rho^c_\spc\geq\epsilon_\rho,\\[2mm]
 \displaystyle
 \frac{\bar\rho_\spc-\epsilon_\rho}
      {\bar\rho_\spc-\widetilde\rho^c_\spc},
 & \widetilde\rho^c_\spc<\epsilon_\rho.
 \end{cases}
 \label{eq:density_limiter}
\end{equation}
Next, let $\widehat{\intener}_\spc$ be the internal energy
\begin{equation}
 \intener_\spc(\U_\spc)
 =\mathcal{E}_\spc-\frac{|\vect{m}_\spc|^2}{2\rho_\spc}
 \label{eq:species_internal_energy}
\end{equation}
of the center scaled by $\theta_{\rho,\spc}$, and
$\epsilon_e=\min(10^{-13},\bar{\intener}_\spc)$ with
$\bar{\intener}_\spc=\intener_\spc(\Uav_\spc)$.  We set
\begin{equation}
 \theta_{e,\spc}
 =\begin{cases}
 1, & \widehat{\intener}_\spc\geq\epsilon_e,\\[2mm]
 \displaystyle
 \frac{\bar{\intener}_\spc-\epsilon_e}
      {\bar{\intener}_\spc-\widehat{\intener}_\spc},
 & \widehat{\intener}_\spc<\epsilon_e,
 \end{cases}
 \quad
 \theta^{\rm pp}_{\spc,ij}=\theta_{\rho,\spc}\,\theta_{e,\spc}.
 \label{eq:energy_limiter}
\end{equation}
Since $\intener_\spc$ is concave on $\rho_\spc>0$,
$\intener_\spc\bigl(\Uav_\spc+t(\U_\spc-\Uav_\spc)\bigr)
\geq(1-t)\bar{\intener}_\spc+t\,\intener_\spc(\U_\spc)$, so the
limited center has internal energy at least $\epsilon_e$.  This is the
limiter of \cite{zhang2010} applied to the center of each species.}

\begin{lemma}[GQL equivalence]\label{lem:gql}
Using the GQL approach \cite{wu2023gql}, we have, for each species $\spc\in\{\ion,\ele\}$, the admissible set
satisfies $\GtF$ defined in \eqref{eq:admissible} is equivalent to $\GtF^*$, where
\begin{equation}\label{eq:gql_equiv}
  \GtF^*
  \coloneqq
  \Bigl\{
    \U\in\mathbb{R}^{16}:
    \Us\cdot\vect{n}_1 > 0
    \;\text{ and }\;
    \Us\cdot\vect{n}^*_\spc > 0
    \;\;\forall\;\vect{u}^*\in\mathbb{R}^3
  \Bigr\},
\end{equation}
with test vectors
$\vect{n}_1 = (1,0,0,0,0)^\top$ and
$\vect{n}^*_\spc
 = (\tfrac{1}{2}|\vect{u}^*|^2,\;-u^{x*},\;-u^{y*},\;
    -u^{z*},\;1)^\top$.
\end{lemma}

\begin{proof}
Expanding directly:
\begin{equation}\label{eq:gql_expand}
  \Us\cdot\vect{n}^*_\spc
  =
  \intener_\spc(\Us)
  + \frac{\rhos}{2}|\us-\vect{u}^*|^2,
\end{equation}
using $\us = \ms/\rhos$ and
$\Es=\intener_{\spc}+|\ms|^2/(2\rhos)$.
Since $\rhos|\us-\vect{u}^*|^2/2\geq 0$, the expression
is positive for all $\vect{u}^*$ if and only if
$\intener_{\spc}(\Us)>0$.
The binding case is $\vect{u}^*=\us$.
\end{proof}
 
\begin{rmk}
In single-fluid MHD~\cite{liu2025pampa}, the test vector
includes a magnetic component $\Bv^*$:
$\vect{n}^*_{MHD}
=(|\vect{u}^*|^2/2,-\vect{u}^*,-\Bv^*,1)^\top\in\mathbb{R}^8$.
In the two-fluid system, $\Bv$ belongs to the separate
EM block and does not enter $\Us$, so
$\vect{n}^*_\spc$ is 5-dimensional with no $\Bv^*$.
This makes the per-species GQL bound simpler
than in ideal MHD.
\end{rmk}

\begin{theorem}[Positivity preservation of the cell averages]
\label{thm:tf_pp_cell_average}
Assume that all blended cell-local quadrature states $\widehat{\U}_{ij}^{Q}$ belong to $\GtF$ and thus $\GtF^*$ from the GQL representation. Moreover, let the
global Lax--Friedrichs speeds $\alpha_{{\rm fl},d}$ of \eqref{eq:alpha_global}
satisfy the corresponding wave-speed bounds and assume that the time
step fulfills
\begin{equation}\label{eq:dtcfl}
    \dt\left(\frac{\alpha_{{\rm fl},1}}{\dx}
+\frac{\alpha_{{\rm fl},2}}{\dy}+\frac{\beta_{\max}}{6}\right)\le\frac16.
\end{equation}
Then
\begin{equation}\label{eq:tfpp-result}
 \Uav_{ij}^{n+1}\in\GtF^*
 \qquad\text{for all }i,j,
\end{equation}

\end{theorem}
\begin{proof}
Applying the forward Euler method to
\eqref{eq:uave_semi}--\eqref{eq:ave_residual}, we obtain
\begin{equation}\label{eq:tfpp-fe}
 \Uav_{ij}^{n+1}
 =\Uav_{ij}^{n}
 -\frac{\dt}{|I_{ij}|}\sum_{e\subset\partial I_{ij}}|e|\,\widehat{\F}_e
 +\dt\,\overline{\Src}_{ij}.
\end{equation}
We fix a cell $I_{ij}$ and a species $\spc\in\{\ion,\ele\}$, and omit
the indices $i,j$ and the superscript $n$ whenever no confusion arises.
Both the limiter \eqref{eq:common_scaling_limiter} and the blending
\eqref{eq:coe_blending} preserve the cell average, as each uses a common
factor at all nine quadrature points. Hence, by \eqref{eq:Simpson},
\begin{equation}\label{eq:tfpp-simpson}
 \Uav_\spc=\sum_Q w_Q\widehat{\U}_\spc^Q,
 \qquad
 w_Q=\begin{cases}
  16/36, & Q=c,\\
   4/36, & Q\in\{LM,RM,BM,TM\},\\
   1/36, & Q\in\{LB,RB,LT,RT\}.
 \end{cases}
\end{equation}
For any given $\vect{u}^*\in\mathbb R^3$, let $\bm{\xi}$ denote either
$\vect{n}_1$ or $\vect{n}^*_\spc$ in \cref{lem:gql}. By assumption,
$\widehat{\U}_\spc^Q\cdot\bm{\xi}>0$ for all $Q$, and hence
$\Uav_\spc\cdot\bm{\xi}>0$.

We first estimate the source term. In view of \eqref{eq:source_terms}
and \eqref{eq:source_simpson9}, we write
\[
 \Uav_\spc=(\bar\rho_\spc,\bar\rho_\spc\bar{\vect{u}}_\spc,
                  \overline{\mathcal E}_\spc)^\top,
 \qquad
 \overline{\Src}_\spc
 =\sum_Q w_Q\Src_\spc(\widehat{\U}_\spc^Q,\widehat{\U}_\mx^Q)
 =(0,\vect{g}_\spc,P_\spc)^\top.
\]
At each quadrature point, we have
$\rs\rhos(\us\cdot\Ev)=\us\cdot[\rs\rhos(\Ev+\us\times\Bv)]$.
After averaging, however, $P_\spc$ need not be equal to
$\bar{\vect{u}}_\spc\cdot\vect{g}_\spc$. We thus set
\[
 \ell_\spc=P_\spc-\bar{\vect{u}}_\spc\cdot\vect{g}_\spc,
 \qquad
 \bar{\intener}_\spc=\intener_\spc(\Uav_\spc)>0.
\]
For any $\beta>0$, it follows from \eqref{eq:gql_expand} that
\begin{equation*}
\begin{aligned}
 &(\overline{\Src}_\spc+\beta\Uav_\spc)\cdot\vect{n}^*_\spc\\
 &\quad=\ell_\spc+\vect{g}_\spc\cdot(\bar{\vect{u}}_\spc-\vect{u}^*)
       +\beta\bar{\intener}_\spc
       +\frac{\beta\bar\rho_\spc}{2}|\bar{\vect{u}}_\spc-\vect{u}^*|^2\\
 &\quad=\frac{\beta\bar\rho_\spc}{2}
       \left|\bar{\vect{u}}_\spc-\vect{u}^*
             +\frac{\vect{g}_\spc}{\beta\bar\rho_\spc}\right|^2
       +\ell_\spc+\beta\bar{\intener}_\spc
       -\frac{|\vect{g}_\spc|^2}{2\beta\bar\rho_\spc}.
\end{aligned}
\end{equation*}
The last expression is nonnegative for all $\vect{u}^*\in\mathbb R^3$
if and only if
$\bar{\intener}_\spc\beta^2+\ell_\spc\beta
 \geq|\vect{g}_\spc|^2/(2\bar\rho_\spc)$.
Taking the larger root of the corresponding quadratic equation, we set
\begin{equation}\label{eq:tfpp-beta}
 \beta_{\spc,ij}
 =\frac{\sqrt{\ell_\spc^2+
       2\bar{\intener}_\spc|\vect{g}_\spc|^2/\bar\rho_\spc}-\ell_\spc}
       {2\bar{\intener}_\spc},
 \qquad
 \beta_{\max}=\max_{i,j}\max_{\spc\in\{\ion,\ele\}}\beta_{\spc,ij}.
\end{equation}
If $\beta_{\spc,ij}=0$, then $\vect{g}_\spc=\vect{0}$ and
$\overline{\Src}_\spc\cdot\vect{n}^*_\spc=\ell_\spc\geq0$.
Since $\overline{\Src}_\spc\cdot\vect{n}_1=0$, we obtain, for both
test vectors,
\begin{equation}\label{eq:tfpp-source}
 \overline{\Src}_\spc\cdot\bm{\xi}
 \geq-\beta_{\spc,ij}\,\Uav_\spc\cdot\bm{\xi}.
\end{equation}
Moreover, if $\beta_{\spc,ij}>0$, equality holds in
\eqref{eq:tfpp-source} for $\bm{\xi}=\vect{n}^*_\spc$ with
$\vect{u}^*=\bar{\vect{u}}_\spc+
\vect{g}_\spc/(\beta_{\spc,ij}\bar\rho_\spc)$. Thus,
$\beta_{\spc,ij}$ is the smallest nonnegative constant for which
\eqref{eq:tfpp-source} holds for all $\vect{u}^*$.

Next, following \cite{liu2025pampa}, we estimate the flux term.
Let $e_{d,-}$ and $e_{d,+}$ denote the two edges of $I_{ij}$
perpendicular to the $d$th coordinate axis, with $d=1,2$ corresponding
to $x,y$, respectively. By \eqref{eq:fluid_fluxes}, we have
\[
 \f_\spc^d\cdot\vect{n}_1=\rhos u_\spc^d,\qquad
 \f_\spc^d\cdot\vect{n}^*_\spc
 =u_\spc^d(\Us\cdot\vect{n}^*_\spc)+\ps(u_\spc^d-u^{d*}).
\]
On the other hand, \eqref{eq:gql_expand} and \eqref{eq:eqn_of_state} give
\[
 \Us\cdot\vect{n}^*_\spc
 \geq\sqrt{2\rhos\intener_\spc(\Us)}\,|\us-\vect{u}^*|,
 \qquad
 \frac{\ps}{\sqrt{2\rhos\intener_\spc(\Us)}}
 =\sqrt{\frac{(\gams-1)\ps}{2\rhos}}<\as.
\]
Since $\F_\spc(\U)\cdot\bm{n}_e=\pm\f_\spc^d$ on $e=e_{d,\pm}$,
the assumed wave-speed bound gives, for both the interior and exterior
traces at each edge quadrature point,
\[
 \big|(\F_\spc(\U)\cdot\bm{n}_e)\cdot\bm{\xi}\big|
 \leq (|u_\spc^d|+\as)\,\Us\cdot\bm{\xi}
 \leq \alpha_{{\rm fl},d}\,\Us\cdot\bm{\xi}.
\]
Substituting these estimates into \eqref{eq:lf_two_state} yields
\begin{equation}\label{eq:tfpp-lf}
\begin{aligned}
 \mathcal F_\spc(\U^-,\U^+;\bm{n}_e)\cdot\bm{\xi}
 &\leq\frac{\alpha_{{\rm fl},d}}{2}
 \big[(\U_\spc^-+\U_\spc^+)-(\U_\spc^+-\U_\spc^-)\big]\cdot\bm{\xi}\\
 &=\alpha_{{\rm fl},d}\,\U_\spc^-\cdot\bm{\xi}.
\end{aligned}
\end{equation}

Notice that the weight of each endpoint in the direction normal to
an edge is $1/6$. Hence, the edge quadrature weight in
\eqref{eq:edge_simpson} is $6w_Q$ at each point $Q$ of the edge.
Summing \eqref{eq:tfpp-lf} with these weights over the two opposite
edges, we obtain
\begin{equation}\label{eq:tfpp-flux}
 \big(\widehat{\F}_{\spc,e_{d,-}}+\widehat{\F}_{\spc,e_{d,+}}\big)
 \cdot\bm{\xi}
 \leq 6\alpha_{{\rm fl},d}
 \sum_{Q\in e_{d,-}\cup e_{d,+}}w_Q\,\widehat{\U}_\spc^Q\cdot\bm{\xi}
 <6\alpha_{{\rm fl},d}\,\Uav_\spc\cdot\bm{\xi}.
\end{equation}
The last inequality is strict since the three quadrature points on
the line through the cell center parallel to these edges give strictly
positive contributions to $\Uav_\spc\cdot\bm{\xi}$ in
\eqref{eq:tfpp-simpson}.

Finally, since $|e_{1,\pm}|=\dy$ and $|e_{2,\pm}|=\dx$, substituting
\eqref{eq:tfpp-source} and \eqref{eq:tfpp-flux} into
\eqref{eq:tfpp-fe} gives, for $\dt>0$,
\begin{equation}\label{eq:tfpp-energy}
 \Uav_{\spc,ij}^{n+1}\cdot\bm{\xi}
 >
 \left[1-6\dt\left(
 \frac{\alpha_{{\rm fl},1}}{\dx}
 +\frac{\alpha_{{\rm fl},2}}{\dy}
 +\frac{\beta_{\spc,ij}}{6}\right)\right]
 \Uav_{\spc,ij}^{n}\cdot\bm{\xi}\geq0,
\end{equation}
where the last inequality follows from \eqref{eq:dtcfl} and
\eqref{eq:tfpp-beta}. This proves \eqref{eq:tfpp-result} by
\cref{lem:gql}, since $\spc\in\{\ion,\ele\}$ and $\vect{u}^*$ were
arbitrary. By the convexity of $\GtF^*$, the same result holds for
the SSP Runge--Kutta method in \cref{sec:ssp_algorithm} provided that
the assumptions of the theorem are satisfied at each stage.
\end{proof}

\subsection{Oscillation control and constraint-aware blending}
\label{sec:oscillation_control}

{In cells selected by the troubled-cell indicator, oscillations are
reduced by blending the point values of each block toward the cell
average,
\begin{equation}
 \widehat\U^Q_{ij,b}
 =\Uav_{ij,b}
 +\theta_{b,K}
  \left(\check\U^Q_{ij,b}-\Uav_{ij,b}\right),
 \qquad 0\leq\theta_{b,K}\leq1,\quad b\in\{F,M\},
 \label{eq:coe_blending}
\end{equation}
where $K$ is the cell $(i,j)$ and $\check\U^Q_{ij}$ are the states after
the projections and the limiter of Sec.~\ref{sec:center_pp_limiter}.
The same factor is used for all nine points of the cell, and ions and
electrons share one fluid factor, so the blend does not create a charge
imbalance at the points.

Since the anchor is the cell average, the nine blended states still
satisfy the Simpson identity, so $\Uav_{ij}$ is not changed and the
scheme stays conservative.  The blended states are convex combinations
of admissible states and are therefore admissible.  The discrete
divergence of a constant is zero, hence
\begin{equation}
 \operatorname{div}_h\widehat{\mathbf B}_{ij}=0,
 \qquad
 \operatorname{div}_h\widehat{\mathbf E}_{ij}
 =\theta_{M,K}\,\frac{\rho_c(\Uav_{ij})}{\epsz}.
 \label{eq:blend_div}
\end{equation}
The divergence constraint is kept exactly; the discrete Gauss law is
kept exactly only where $\theta_{M,K}=1$, and in a troubled cell it is
violated by $(1-\theta_{M,K})\rho_c(\Uav_{ij})/\epsz$.  No projection
or limiter is applied after the blend, the blended states are used
directly in the fluxes and sources.

We define $\theta_{b,K}$ for the fluid block $F$ (ions and electrons
together) and the field block $M$, following \cite{PAMPA_dg_unstructured},
with one fluid factor $\theta_{F,K}=\min(\theta_{I,K},\theta_{E,K})$.
The factors are computed from the stage input, before the corrections,
\begin{equation}\label{eq:oe_theta}
  \theta_{b,K}=\exp\Bigl(-\frac{C}{N_K}\sum_{e\subset\partial K}
  \frac{\alpha_{b,e}\,\dt_b}{\ell_{e,K}}\,\sigma_{b,e}\Bigr),
  \qquad
  \sigma_{b,e}=\frac{1}{\mathcal M_b}\sum_{1\le|\alpha|\le2}
  \omega_\alpha\,\ell_{e,K}^{|\alpha|}\,\mathcal J^{\alpha}_{b,e},
\end{equation}
where $N_K$ is the number of edges of $K$, $\ell_{e,K}=2|K|/|e|$, $C/N_K=3.5$,
$\omega_{(1,1)}=2$ and $\omega_\alpha=1$ otherwise.
% FIX 3 (boundary): code sums over interior and periodic edges only
The sum runs over the interior and periodic edges of $K$.
The derivative jumps across an edge $e$ are measured in the norm induced by
the Hessian $\mathsf H_b$ of the entropy,
\begin{equation}\label{eq:oe_jump}
  \mathcal J^{\alpha}_{b,e}=\Bigl(\frac1{|e|}\int_e
  [\![\partial^\alpha\mathbf U_b]\!]^{\mathsf T}\mathsf H_b\,
  [\![\partial^\alpha\mathbf U_b]\!]\,\mathrm d\ell\Bigr)^{1/2},
\end{equation}
where $\mathsf H_F$ is the Hessian of $\eta_F=-\sum_s\rho_s\varsigma_s/(\gamma-1)$,
$\varsigma_s=\ln(p_s\rho_s^{-\gamma})$, evaluated at the mean of the two
adjacent cell averages, and $\mathsf H_M=\operatorname{diag}(\muz^{-1}\mathsf I,
\epsz\mathsf I)$ is the Hessian of the electromagnetic energy
\cite{harten1983,tadmor1987}. In the earlier work \cite{cosdg}, the Hessian was also incorporated into the jump term to define an alternative parameter that proved effective in suppressing spurious oscillations. The normaliser $\mathcal M_b$ is the same norm
of the deviation of $\mathbf U_b$ from its domain average, taken over all
cell averages and point values. For the wave
speeds we take $\alpha_{F,e}=\max_s(|\mathbf u_s\cdot\boldsymbol n_e|+a_s)$ and the Alfv\'en
speed $\alpha_{M,e}=|\mathbf B|/\sqrt{\muz(\rho_I+\rho_E)}$; with the speed
of light in place of the latter, the field block is over-damped.

Since the time step is limited by $c$, the time step in \eqref{eq:oe_theta}
is replaced by the reference steps
\begin{equation}\label{eq:oe_dtb}
  \dt_F=\frac{\CFLref}{6}\,\frac{1}{\alpha_{F,x}/\dx+\alpha_{F,y}/\dy},
  \qquad
  \dt_M=\frac{\CFLref}{6}\,\frac{1}{c/\dx+c/\dy},
\end{equation}
with the factor $1/6$ of \cite{liu2025pampa}. Thus $\theta_{F,K}$ is
independent of $c$, and both factors are independent of the CFL number;
we use $\CFLref=0.4$ in all computations.

The blending \eqref{eq:coe_blending} is restricted to troubled cells. Since
speed-based criteria such as \cite{liu2025pampa} mark smooth steep
structures and miss weak electron-scale oscillations in the two-fluid
system, we use the indicator of \cite{fu2017new}: for each species $s$ and
$q\in\{\rho_s,\mathcal{E}_s\}$, a cell $K$ is troubled if
\begin{equation}\label{eq:fushu}
  \frac{\sum_{K'\in S_K}\bigl|\bar p_K-\bar p^{(K)}_{K'}\bigr|}
       {\max_{K'\in S_K\cup\{K\}}|\bar p_{K'}|}>C_k,
  \qquad C_k=0.03,
\end{equation}
where $\bar p^{(K)}_{K'}$ is the average over $K$ of the reconstruction of
the edge neighbour $K'\in S_K$. On non-periodic domains, cells touching
the boundary are also marked. Elsewhere $\theta_{b,K}=1$; in smooth
regions no cell is marked and the accuracy is unaffected.
}
hg

\JA{}
\subsection{SSP time integration and stage algorithm}
\label{sec:ssp_algorithm}

Let $\mathcal{L}_{\rm av}$ denote the right-hand side of
\eqref{eq:uave_semi}--\eqref{eq:ave_residual} and let $\mathcal{L}_{\rm pv}$
denote the collection of point-value operators in
\eqref{eq:pv_update_edge}--\eqref{eq:pv_update_corner}.  The third-order
SSP Runge--Kutta method is
\begin{equation}
\begin{aligned}
 \mathbf{Q}^{(1)}
 &=\mathbf{Q}^{n}+\dt\mathcal{L}(\mathbf{Q}^{n}),\\
 \mathbf{Q}^{(2)}
 &=\frac34\mathbf{Q}^{n}
 +\frac14\left\{\mathbf{Q}^{(1)}
 +\dt\mathcal{L}(\mathbf{Q}^{(1)})\right\},\\
 \mathbf{Q}^{n+1}
 &=\frac13\mathbf{Q}^{n}
 +\frac23\left\{\mathbf{Q}^{(2)}
 +\dt\mathcal{L}(\mathbf{Q}^{(2)})\right\},
\end{aligned}
 \label{eq:ssprk3}
\end{equation}

%where $\mathbf{Q}$ contains $\Uav$ and all interface values $\W$.
%At every forward-Euler substep, the spatial operator is assembled in the
%following order: \YL{to consistent with the codes, describe the order of correction of point values}
%\begin{enumerate}
% \item map the interface values from $\W$ to $\U$;
% \item apply the cell-local magnetic and electric %projections and retain
%       the resulting one-sided states;
% \item recompute the center state, apply the positivity limiter, and
 %      restore the Simpson decomposition;
 %\item apply constraint-aware oscillation control in troubled cells,
 %      followed, if necessary, by electric reprojection and a second
 %      center correction;
 %\item evaluate the two-state face fluxes, the positive-weight Simpson
 %      source quadrature, and the nonconservative point-value residuals;
 %\item advance both sets of degrees of freedom through the current SSP
 %      stage.
%\end{enumerate}

where $\mathbf{Q}$ contains $\Uav$ and all interface values $\W$.
In every forward-Euler substep. The
corrections act on a local copy of each cell's eight interface values, the
stored values $\W$ are left unchanged.
\begin{enumerate}
 \item compute the oscillation-control factors from the uncorrected stage
       state, one per block, with one common value for ions and electrons;
 \item convert the interface values from $\W$ to $\U$;
 \item project $\mathbf{B}$ to be discretely divergence free;
 \item project $\mathbf{E}$ to satisfy the discrete Gauss law with the
       charge density of the current cell averages;
 \item recover the cell-center state by Simpson's rule and apply the
       positivity limiter to each species; the cell average is unchanged;
 \item blend each block toward its cell average with the factors from
       step~1;
 \item using the corrected states, compute the face fluxes, the Simpson
       source quadrature and the point-value residuals;
 \item update $\Uav$ and $\W$.
\end{enumerate}
Boundary conditions are applied to each completed RK stage.

\section{High-order time integration}
\label{sec:time}

The cell averages evolve by $\dd\Uav_{ij}/\dd t=-\mathcal R_{ij}$, see \eqref{eq:uave_semi}--\eqref{eq:ave_residual}, and each point value by
$\dd\W^{\sigma}/\dd t=\mathcal Q^{\sigma}$, where $\mathcal Q^{\sigma}$ denotes the
right-hand side of \eqref{eq:pv_update_edge} and of its analogues at the other
point locations. Both systems are advanced by the same third-order SSP
Runge--Kutta method~\cite{shu1988}. With $(\cdot)^{(0)}=(\cdot)^{n}$ and
$(\cdot)^{(3)}=(\cdot)^{n+1}$, stage $k=1,2,3$ reads
\begin{subequations}\label{eq:ssprk3}
\begin{align}
  \Uav_{ij}^{(k)} &= a_k\,\Uav_{ij}^{n}
     + b_k\Bigl[\Uav_{ij}^{(k-1)}-\dt\,\mathcal R_{ij}\bigl(\Uav^{(k-1)},\W^{(k-1)}\bigr)\Bigr],
     \label{eq:ssprk3_ave}\\
  \W^{\sigma,(k)} &= a_k\,\W^{\sigma,n}
     + b_k\Bigl[\W^{\sigma,(k-1)}+\dt\,\mathcal Q^{\sigma}\bigl(\Uav^{(k-1)},\W^{(k-1)}\bigr)\Bigr],
     \label{eq:ssprk3_pt}
\end{align}
\end{subequations}
with
\[
  (a_1,b_1)=(0,1),\qquad
  (a_2,b_2)=\bigl(\tfrac34,\tfrac14\bigr),\qquad
  (a_3,b_3)=\bigl(\tfrac13,\tfrac23\bigr).
\]
Both updates in a stage use the same states, and the oscillation
elimination of \cref{sec:oscillation_control} is applied at every
stage before the residuals are evaluated. In view of
\cref{thm:tf_pp_cell_average}, we choose the time step as
\begin{equation}\label{eq:dt}
\begin{aligned}
 \dt=\min\Bigg\{\,
 &\CFL\,\frac{1/6}{\alpha_1/\dx+\alpha_2/\dy},\;
 \frac{1/6}{\alpha_{{\rm fl},1}/\dx+\alpha_{{\rm fl},2}/\dy+\beta_{\max}/6},\\
 &\CFL\,\frac{\min(\dx,\dy)}{\max(\alpha_1,\alpha_2)}
 \Bigg\},
\end{aligned}
\end{equation}

where $0<\CFL\leq1$,
$\alpha_d=\max\{\alpha_{{\rm fl},d},c\}$, $d=1,2$,
and $\beta_{\max}$ is defined in \eqref{eq:tfpp-beta}.
The second restriction ensures the positivity of the cell
averages in the presence of the Lorentz source terms.
Since the third-order SSP Runge--Kutta method can be written
as convex combinations of forward Euler updates, the
positivity-preserving property follows from
\cref{thm:tf_pp_cell_average}, provided that the corresponding
time-step restriction is satisfied at every stage.

\section{Numerical Simulations}
\label{sec:results}
This section tests the accuracy and robustness of the proposed scheme. We start with a smooth problem that has a known solution, and then we consider the one- and two-dimensional two-fluid problems from~\cite{Agnihotri2024, Hakim2006, Abgrall2014}. Unless stated otherwise, all computations use $\gamma_\ion=\gamma_\ele=5/3$, the $\CFL=0.4$ in \eqref{eq:dt}, and the meshes are uniform with $\Ncell$ cells in each direction.
In some test cases, source terms are characterised by the normalized ion Larmor radius and by the
Debye length of the ions normalized by it~\cite{kumar2012entropy,Abgrall2014},
\begin{equation}\label{eq:rg_lD}
  \rg=\frac{r_g}{x_0}=\frac{m_\ion u_{\ion,0}}{q_\ion B_0 x_0},\qquad
  \lD=\frac{\lambda_D}{r_g}=\frac{1}{r_g}\sqrt{\frac{\epsz u_{\ion,0}^2}{n_0 q_\ion}},
\end{equation}
where $u_{\ion,0}$, $B_0$, $n_0$ and $x_0$ are the reference ion thermal velocity,
magnetic field, number density and length. In two dimensions, following
\cite{wang2020,Agnihotri2024}, the ion charge-to-mass ratio is
$r_\ion=1/(d_\ion\sqrt{\rho_\ion\muz})$ with $\muz=1$, where the ion inertial length
$d_\ion=L/(\massratio)$ is the domain size $L$ divided by the mass ratio.

\subsection{Accuracy}
\label{sec:res:mms}
Following \cite{kumar2012entropy,Agnihotri2024}, we use the forced-solution
approach, the forcing term $-\bigl(2+\sin(2\pi(x-t))\bigr)$ is added to the
right-hand side of the equation for $E_x$ in \eqref{eq:tf_cons_form}. The domain is
$[0,1]$ with periodic boundary conditions, $r_\ion=1$, $r_\ele=-2$ and
$\cl=\epsz=1$. The initial data are $\rho_\ion=\rho_\ele=2+\sin(2\pi x)$,
$u_{\spc,x}=1$, $p_\spc=1$, $B_y=\sin(2\pi x)$ and $E_z=-\sin(2\pi x)$, all
other variables being zero, and the exact solution is
\begin{equation}\label{eq:mms}
  \rho_\ion=\rho_\ele=2+\sin\bigl(2\pi(x-t)\bigr),\qquad
  B_y=-E_z=\sin\bigl(2\pi(x-t)\bigr),
\end{equation}
with constant velocity and pressure.\Cref{tab:mms} shows the $L^1$ errors of the cell averages at $t=2$. The
scheme is third-order accurate in all variables. 

\begin{table}[tbhp]
\footnotesize
\caption{Accuracy test: $L^1$ errors of the cell averages at $t=2$ and
  observed orders.}
\label{tab:mms}
\centering
\begin{tabular}{r cc cc cc cc}
\toprule
 & \multicolumn{2}{c}{$\rho_\ion$} & \multicolumn{2}{c}{$\rho_\ele$}
 & \multicolumn{2}{c}{$B_y$} & \multicolumn{2}{c}{$E_z$}\\
\cmidrule(lr){2-3}\cmidrule(lr){4-5}\cmidrule(lr){6-7}\cmidrule(lr){8-9}
$\Ncell$ & error & order & error & order & error & order & error & order\\
\midrule
20  & 2.778e-03 & --   & 2.734e-03 & --   & 3.567e-03 & --   & 3.597e-03 & --  \\
40  & 3.266e-04 & 3.09 & 3.248e-04 & 3.07 & 4.528e-04 & 2.98 & 4.564e-04 & 2.98\\
80  & 4.012e-05 & 3.03 & 3.982e-05 & 3.03 & 5.685e-05 & 2.99 & 5.728e-05 & 2.99\\
160 & 4.993e-06 & 3.01 & 4.957e-06 & 3.01 & 7.115e-06 & 3.00 & 7.169e-06 & 3.00\\
320 & 6.240e-07 & 3.00 & 6.191e-07 & 3.00 & 8.897e-07 & 3.00 & 8.965e-07 & 3.00\\
\bottomrule
\end{tabular}
\end{table}

\subsection{Two-fluid shock tube}
\label{sec:res:st}
We consider the two-fluid generalisation of the Brio-Wu shock tube
\cite{Brio1988}, which has been used as a benchmark in
\cite{Shumlak2003,Hakim2006,loverich2011,kumar2012entropy,Abgrall2014,amano2015divergence,Agnihotri2024}.
The domain is $[0,1]$ with outflow boundaries. The initial condition is
$\vect{u}_\ion=\vect{u}_\ele=0$, $\Ev=0$, $B_x=0.75$, $B_z=0$ and
\[
  (\rho_\ion,\,p_\ion,\,p_\ele,\,B_y)=
  \begin{cases}(1,\ 0.5,\ 0.5,\ 1), & x<0.5,\\ (0.125,\ 0.05,\ 0.05,\ -1), & x>0.5,\end{cases}
  \qquad \rho_\ele=\rho_\ion\,m_\ele/m_\ion .
\]
As in \cite{Agnihotri2024}, $\massratio=1836$,
$\gamma_\ion=\gamma_\ele=5/3$, $\rg=0.1$, $\lD=0.01$ and $\cl=100$. The
pressures $5\times10^{-5}$ and $5\times10^{-6}$ given in
\cite{kumar2012entropy,Agnihotri2024} are in units of $p_0=10^{-4}$
\cite{kumar2012entropy}.

\begin{figure}[tbhp]
  \centering
  \includegraphics{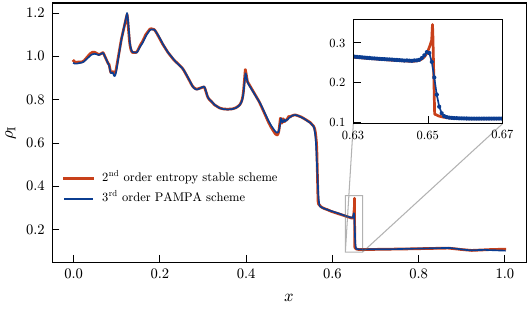}
  \caption{Two-fluid shock tube, $\rg=0.1$: ion density at $t=0.1$. Present
    scheme with $1500$ cells and second-order scheme with $10\,000$ cells
    \cite{Agnihotri2024}. Inset, the shock near $x=0.65$.}
  \label{fig:st1}
\end{figure}

In \cref{fig:st1} we present the ion density at the final time $t=0.1$,
computed with the present scheme on $1500$ cells, together with the
second-order entropy stable solution of \cite{Agnihotri2024} on
$10\,000$ cells. Both schemes produce similar results, although our mesh is
about seven times coarser. The only visible difference is the narrow peak just behind the shock (inset), which is not resolved on $1500$ cells.

\subsection{Soliton propagation}
\label{sec:res:sol}
Simulations of soliton propagation in two-fluid plasma are presented in
\cite{Baboolal2001,Hakim2006,kumar2012entropy,Abgrall2014,Agnihotri2024}.
Following \cite{Agnihotri2024}, we consider the domain $[0,12]$ with periodic
boundaries and the initial condition
\[
  \rho_\ion=1+\exp\bigl(-25\abs{x-4}\bigr),\qquad \rho_\ele=\rho_\ion/25,\qquad
  p_\ele=5\rho_\ion,\qquad p_\ion=p_\ele/100,
\]
with $\vect{u}_\ion=\vect{u}_\ele=0$ and $\Bv=\Ev=0$. The parameters are
$\massratio=25$, $\gamma_\ion=\gamma_\ele=5/3$, $\lD=1$ and $\cl=10$, and we
consider the Larmor radii $\rg=10^{-2}$ and $10^{-4}$.

\begin{figure}[tbhp]
  \centering
  \includegraphics{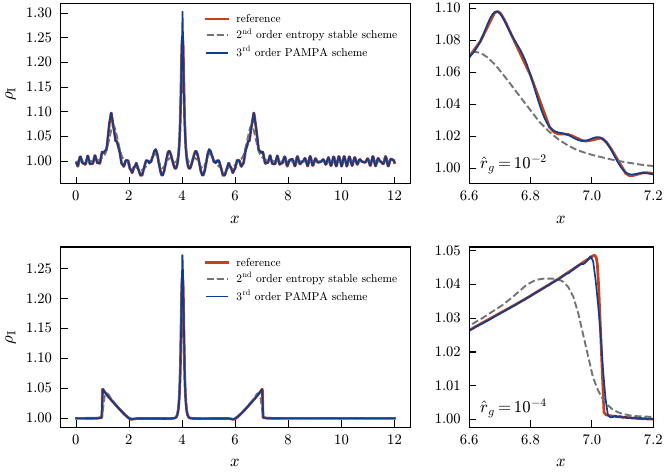}
  \caption{Soliton propagation, $\rg=10^{-2}$ (top) and $\rg=10^{-4}$
    (bottom): ion density at $t=5$ with $1500$ cells, together with the
    reference solution (second-order IMEX scheme \cite{Abgrall2014},
    $20\,000$ cells) and the second-order entropy stable scheme
    \cite{Agnihotri2024} with $1500$ cells. Right: close-up of the
    right-moving pulse.}
  \label{fig:sol1}
\end{figure}

In \cref{fig:sol1} we present the ion density at the final time $t=5$,
computed with the present scheme on $1500$ cells, together with the
reference solution computed with the second-order IMEX finite volume scheme
of \cite{Abgrall2014} on $20\,000$ cells and the solution of the
second-order entropy stable scheme of \cite{Agnihotri2024} on $1500$ cells.
The initial density hump splits into two pulses travelling in opposite
directions. For $\rg=10^{-2}$ the pulses are followed by short dispersive
waves, which the present scheme resolves as in the reference solution,
whereas the second-order scheme on the same mesh damps them. For $\rg=10^{-4}$ the pulses have steep fronts, the present scheme captures them without oscillations, at the correct location and with the correct height,
whereas the second-order scheme smears them. In both cases the central peak is slightly higher than in the reference solution.

\subsection{Orszag--Tang vortex}
\label{sec:res:ot}
The Orszag-Tang vortex \cite{Orszag1979} is a standard test for MHD codes, its two-fluid version was considered in \cite{wang2020,Agnihotri2024}. The domain is $[0,2\pi]^2$ with
periodic boundaries, and the initial condition is
\[
\begin{aligned}
  &\rho_\ion=\tfrac{25}{26}\rho,\quad \rho_\ele=\tfrac{1}{26}\rho,\quad
   p_\ion=p_\ele=\tfrac{\gamma}{2},\\
  &\vect{u}_\ion=\vect{u}_\ele=(-\sin y,\,\sin x,\,0),\quad
   \Bv=(-\sin y,\,\sin 2x,\,0),
\end{aligned}
\]
with $\rho=25/9$, $\gamma_\ion=\gamma_\ele=\gamma=5/3$ and
$\Ev=-\vect{u}_\ion\times\Bv/\cl$. The parameters are $\massratio=25$,
$r_\ion=2.434602$, $r_\ele=-60.865062$ and $\cl=20$.

\begin{figure}[tbp]
  \centering
  \includegraphics[width=\textwidth]{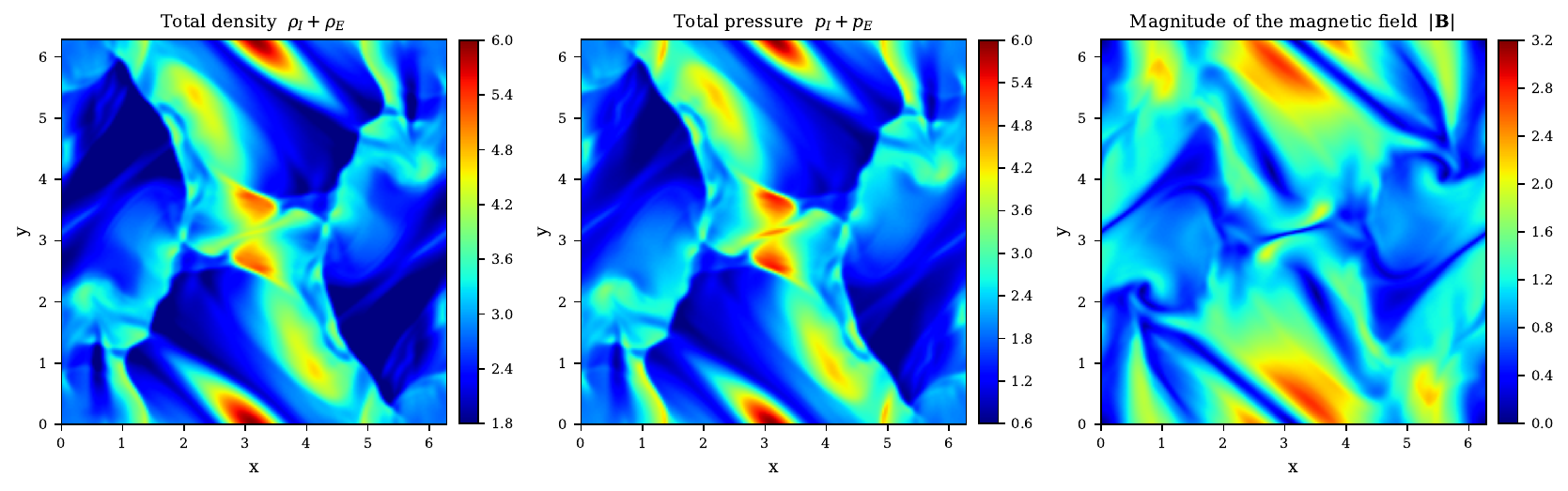}\\[2pt]
  \caption{Orszag-Tang vortex at $t=\pi$: total density, total pressure and
    $\abs{\Bv}$ with $200^2$ cells .}
  \label{fig:ot_s1}
\end{figure}

\begin{figure}[tbp]
  \centering
  \includegraphics[width=0.9\textwidth]{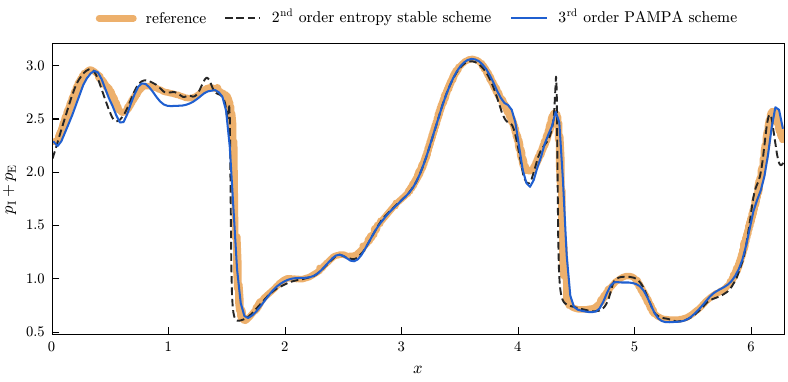}
  \caption{Orszag--Tang vortex at $t=\pi$: total pressure along $y=1.9634$
    with $200^2$ cells, together with the reference solution (second-order
    IMEX scheme \cite{Abgrall2014}, $1024^2$ cells, as given in
    \cite{Agnihotri2024}) and the second-order entropy stable scheme
    \cite{Agnihotri2024} with $1024^2$ cells.}
  \label{fig:ot_cut}
\end{figure}

\Cref{fig:ot_s1} shows the total density, the total pressure and
$\abs{\Bv}$ at the final time $t=\pi$ on $200^2$ cells. In
\cref{fig:ot_cut} the total pressure along $y=1.9634$ on $200^2$ cells is
compared with the reference solution of \cite{Agnihotri2024}, computed with
the second-order IMEX finite volume scheme of \cite{Abgrall2014} on
$1024^2$ cells, and with the solution of the second-order entropy stable
scheme of \cite{Agnihotri2024} on $1024^2$ cells. Although its mesh is coarser in each direction, the
present scheme is close to the reference along the whole cut. The second-order scheme overshoots the reference just to the left of
both shocks, whereas the present scheme
reproduces the peak values there. 

% % \begin{figure}[htbp]
% %   \centering
% %   \includegraphics[width=\textwidth]{orszag_tang_fig4.png}
% %   \caption{Orszag--Tang vortex at $t=\pi$, $200^2$ cells: total
% %     density, total pressure and $|\Bv|$.}
% %   \label{fig:ot}
% % \end{figure}

\subsection{Rotor}
\label{sec:res:rotor}
We consider the two-fluid generalization~\cite{Agnihotri2024} of the MHD
rotor problem \cite{balsara1999,toth2000,fuchs2011}. The domain is
$[-0.5,1.5]^2$ with outflow boundaries. With $r=\abs{(x,y)-(0.5,0.5)}$ and
$f=(0.115-r)/0.015$, the total density $\rho=\rho_\ion+\rho_\ele$ and the
common velocity $\vect{u}_\ion=\vect{u}_\ele=\vect{u}$ are initially
\[
  (\rho,\ \vect{u})=
  \begin{cases}
   \bigl(10,\ \vect{w}/0.1\bigr), & r<0.1,\\
   \bigl(1+9f,\ f\,\vect{w}/r\bigr), & 0.1\le r\le0.115,\\
   (1,\ \vect{0}), & r>0.115,
  \end{cases}
  \qquad \vect{w}=(0.5-y,\,x-0.5,\,0),
\]
with $\rho_\ion=\tfrac{25}{26}\rho$, $\rho_\ele=\tfrac{1}{26}\rho$,
$p_\ion=p_\ele=0.25$, $\Bv=(2.5/\sqrt{4\pi},0,0)$ and
$\Ev=-\vect{u}\times\Bv/\cl$. The parameters are $\massratio=25$,
$\gamma_\ion=\gamma_\ele=5/3$, $r_\ion=25.495097$, $r_\ele=-637.377439$ and
$\cl=20$, and the final time is $t=0.295$.

\begin{figure}[tbp]
  \centering
  \includegraphics[width=\textwidth]{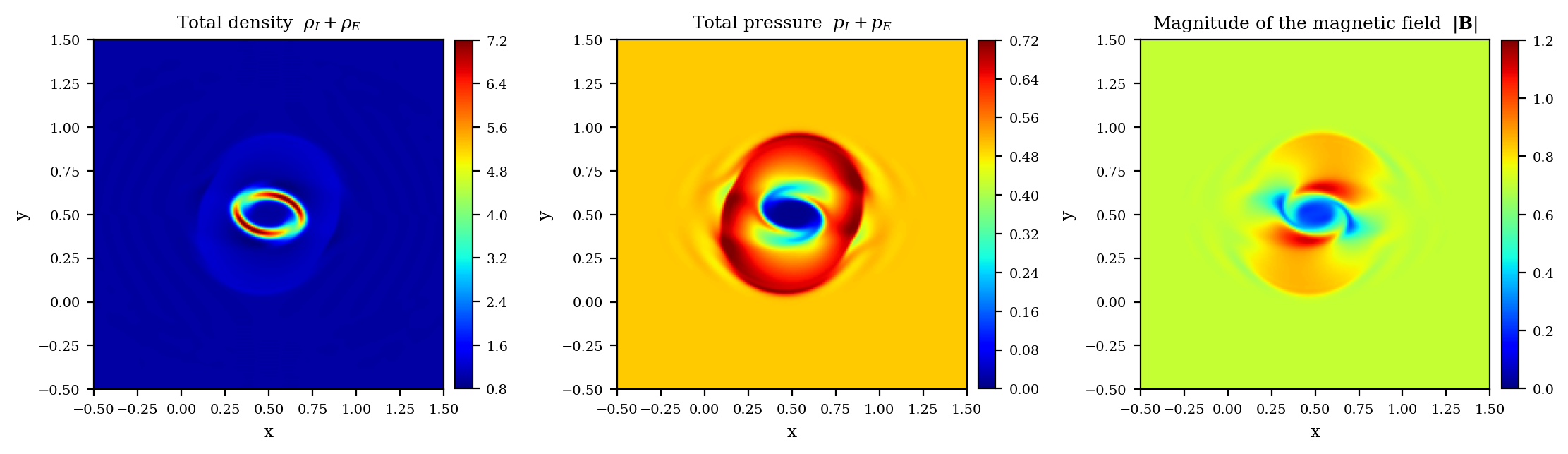}\\[2pt]
  \caption{Rotor at $t=0.295$: total density, total pressure and $\abs{\Bv}$
    with $200^2$ cells.}
  \label{fig:rotor}
\end{figure}

\begin{figure}[tbp]
  \centering
  \includegraphics[width=\textwidth]{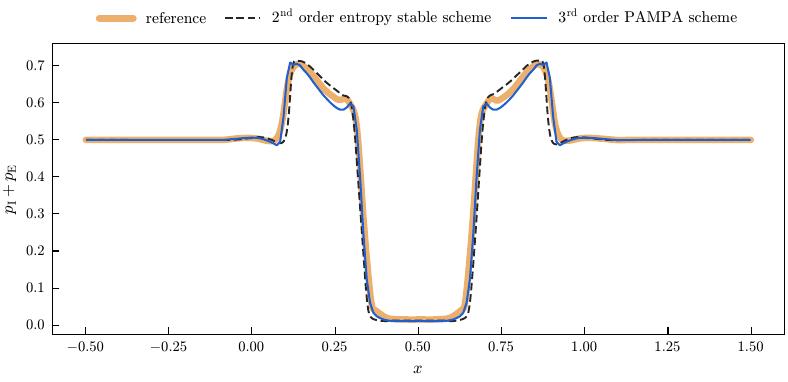}
  \caption{Rotor at $t=0.295$: total pressure along $y=0.5$ with $200^2$
    cells, together with the reference solution (second-order IMEX scheme
    \cite{Abgrall2014}, $1024^2$ cells) and the second-order entropy stable
    scheme \cite{Agnihotri2024} with $512^2$ cells, both as given in
    \cite{Agnihotri2024}.}
  \label{fig:rotorcut}
\end{figure}

\Cref{fig:rotor} shows the total density, the total pressure and $\abs{\Bv}$
at $t=0.295$ on $200^2$ cells. In \cref{fig:rotorcut} the total
pressure along $y=0.5$ on $200^2$ cells is compared with the reference
solution of \cite{Agnihotri2024}, computed with the second-order IMEX finite
volume scheme of \cite{Abgrall2014} on $1024^2$ cells, and with the
second-order entropy stable scheme of \cite{Agnihotri2024} on $512^2$ cells.
The present scheme is close to the reference along the whole cut. 

% \begin{figure}[htbp]
%   \centering
%   \includegraphics[width=\textwidth]{rotor400.pdf}
%   \caption{Rotor at $t=0.295$, $400^2$ cells.}
%   \label{fig:rotor400}
% \end{figure}

% \begin{figure}[htbp]
%   \centering
%  \includegraphics[width=0.72\textwidth]{rotor400_cut.pdf}
%  \caption{Rotor at $t=0.295$, $400^2$ cells, total pressure $p_\ion+p_\ele$ along the centre cut $y=0.5$,
%     }
%   \label{fig:rotor400cut}
% \end{figure}

\subsection{Magnetic reconnection}
\label{sec:res:gem}
We consider the GEM magnetic reconnection challenge \cite{Birn2001} for the
two-fluid equations \cite{Hakim2006,loverich2011,wang2020,Agnihotri2024}.
Following \cite{Agnihotri2024}, the domain is
$[-L_x/2,L_x/2]\times[-L_y/2,L_y/2]$ with $L_x=8\pi$ and $L_y=4\pi$, periodic
in $x$ and with conducting walls at $y=\pm L_y/2$. With
$n=\operatorname{sech}^2(y/\lambda)+0.2$ and $\lambda=0.5$, the initial
condition is
\[
\begin{gathered}
  \rho_\ion=n,\qquad \rho_\ele=\frac{n}{25},\qquad p_\ion=\frac{5n}{12},\qquad
  p_\ele=\frac{p_\ion}{5},\qquad
  \rho_\ele u_{\ele,z}=-\frac{1}{\lambda\,r_\ele}\operatorname{sech}^2\frac{y}{\lambda},\\
  B_x=\tanh\frac{y}{\lambda}-\psi_0\frac{\pi}{L_y}\cos\frac{2\pi x}{L_x}\sin\frac{\pi y}{L_y},
  \qquad
  B_y=\psi_0\frac{2\pi}{L_x}\sin\frac{2\pi x}{L_x}\cos\frac{\pi y}{L_y},
\end{gathered}
\]
with $\psi_0=0.1$, all other variables being zero. The parameters are
$\massratio=25$, $r_\ion=1$, $r_\ele=-25$, $\gamma_\ion=\gamma_\ele=5/3$ and
$\cl=10$, and the final time is $t=40$.

The two-fluid equations contain no resistivity. As in
\cite{amano2015divergence}, we add for this test a friction force between the
species,
\[
  \vect{R}_\ion=-\vect{R}_\ele=-\frac{\eta_*\,\omega_p}{r_\ion-r_\ele}\,
  r_\ion\rho_\ion(\vect{u}_\ion-\vect{u}_\ele),\qquad
  \omega_p^2=\frac{r_\ion^2\rho_\ion+r_\ele^2\rho_\ele}{\epsz},
\]
to the momentum equations, and its work $\vect{R}_\spc\cdot\vect{u}_c$, with
$\vect{u}_c$ the centre-of-mass velocity, to the energy equations, so that
the total momentum and energy are conserved. For a neutral plasma it damps
the current at the rate $\eta_*\omega_p$. We take $\eta_*=5\cdot10^{-3}$,
which gives at unit ion density the same damping rate as the resistivity
$\eta=0.01$ used in~\cite{bhoriya_high-order_2023}.

\begin{figure}[tbp]
  \centering
  \includegraphics[width=\textwidth]{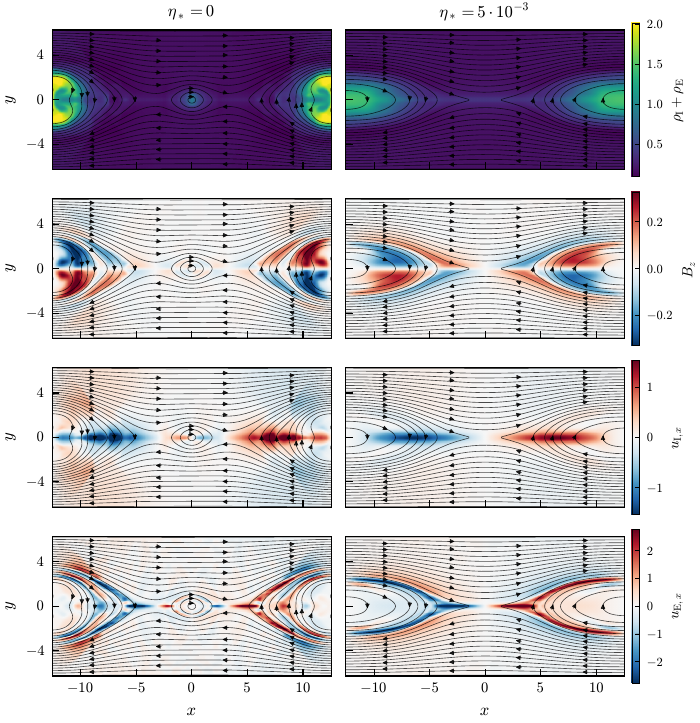}
  \caption{Magnetic reconnection at $t=25$ with $256\times128$ cells, without
    (left, $\eta_*=0$) and with (right, $\eta_*=5\cdot10^{-3}$) the resistive
    term: total density, $B_z$, $u_{\ion,x}$ and $u_{\ele,x}$ with magnetic
    field lines.}
  \label{fig:gemfields}
\end{figure}

\begin{figure}[tbp]
  \centering
  \includegraphics[width=\textwidth]{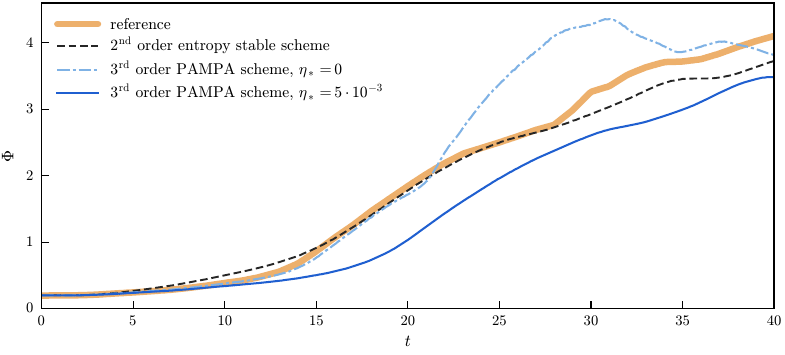}
  \caption{Magnetic reconnection: reconnected flux $\Phi$ with
    $256\times128$ cells, without and with the resistive term, together with
    the reference result of \cite{Hakim2006} and the second-order entropy
    stable scheme \cite{Agnihotri2024} with $512\times256$ cells, both as
    given in \cite{Agnihotri2024}.}
  \label{fig:gemflux}
\end{figure}

In \cref{fig:gemfields} we present the total density, $B_z$, $u_{\ion,x}$
and $u_{\ele,x}$ with the magnetic field lines at $t=25$, computed with
$256\times128$ cells without and with the resistive term. In
\cref{fig:gemflux} we plot the reconnected flux
$\Phi(t)=\frac12\int_{-L_x/2}^{L_x/2}\abs{B_y(x,0,t)}\,\dd x$, together with
the reference result of \cite{Hakim2006} and the second-order entropy stable
scheme \cite{Agnihotri2024} on $512\times256$ cells. With the resistive term,
the reconnection proceeds through a single X-point, and $\Phi$ has the same
shape as for the second-order scheme, the largest reconnection
rate is the same for both schemes. Without the resistive term, a
magnetic island forms at the centre of the current sheet
and grows, $\Phi$ then also counts the flux inside the island and rises above
the reference. The formation of such islands is known for this problem~\cite{loverich2011}, and in~\cite{amano2015divergence} they are removed by a small resistivity.

\section{Outlook}\label{sec_conclusion}
In this paper, we developed a third-order accurate, positivity-preserving PAMPA scheme for the two-fluid model \eqref{eq:tf_fluid} on Cartesian meshes. The proposed method is provably structure-preserving, and numerical simulations in one and two dimensions demonstrate the accuracy and robustness of the approach, including for the challenging GEM magnetic reconnection problem.

An important direction for future research is the further analytical investigation of the two-fluid model and its numerical approximation. In particular, establishing stability and convergence results in the framework of dissipative weak and measure-valued solutions, following the spirit of \cite{zbMATH07701007,jaya2026,zbMATH07726059} and references therein, would provide a deeper understanding of the behaviour of the numerical scheme beyond smooth solution regimes. Moreover, incorporating the entropy structure of the two-fluid system more directly into the numerical formulation could lead to entropy-stable discretizations and provide additional guarantees for the physically consistent approximation of complex plasma dynamics. These developments would help establish a more comprehensive framework for robust and structure-preserving numerical methods for two-fluid plasma models.

\section*{Acknowledgement}
We are grateful to Prof. Kailiang Wu of the Southern University of Science and Technology, China, for his insightful comments and constructive suggestions, which have led to substantial improvements in this work.

\bibliographystyle{siamplain}
\bibliography{reference}
\end{document}